\documentclass[11pt]{article}
\usepackage[table]{xcolor}
\usepackage[a4paper,margin=1in]{geometry}
\usepackage{amsmath,amssymb,amsfonts,amsthm,mathtools,bm}
\usepackage{booktabs}
\usepackage{array}
\usepackage{graphicx}
\usepackage{placeins}
\usepackage{xcolor}
\usepackage{hyperref}
\usepackage{enumitem}
\usepackage{microtype}
\usepackage{caption}
\usepackage{verbatim}
\usepackage{subcaption}
\usepackage{algorithm}
\usepackage{algpseudocode}
\usepackage{placeins}
\usepackage{amsmath}
\usepackage{booktabs}
\usepackage{graphicx}
\usepackage{subcaption}
\usepackage{bbm}
\def\mydefb#1{\expandafter\def\csname b#1\endcsname{\bm{#1}}}
\def\mydefallb#1{\ifx#1\mydefallb\else\mydefb#1\expandafter\mydefallb\fi}
\mydefallb ABCDEFGHIJKLMNOPQRSTUVWXYZabcdeghijklnopqrstuvwxyz\mydefallb
\usepackage[alignedforall]{lpform} 
\def\mydefgreek#1{\expandafter\def\csname b#1\endcsname{\text{\boldmath$\mathbf{\csname #1\endcsname}$}}}
\def\mydefallgreek#1{\ifx\mydefallgreek#1\else\mydefgreek{#1}%
	\lowercase{\mydefgreek{#1}}\expandafter\mydefallgreek\fi}
\mydefallgreek {beta}{Gamma}{alpha}{Delta}{epsilon}{Omega}{Theta}{Iota}{Lambda}{kappa}{mu}{nu}{Xi}{Pi}{chi}{rho}{Sigma}{Psi}{tau}\mydefallgreek

\RequirePackage[authoryear]{natbib}

\newtheorem{theorem}{Theorem}

\newtheorem{property}{Property}

\newtheorem{corollary}{Corollary}
\newtheorem{assumption}{Assumption}

\theoremstyle{remark}

\usepackage{booktabs}
\usepackage{makecell}
\usepackage{adjustbox}
\usepackage{threeparttable}

\hypersetup{
  colorlinks=true,
  linkcolor=blue!55!black,
  citecolor=blue!55!black,
  urlcolor=blue!55!black
}

\newcommand{\E}{\mathbb E}
\newcommand{\Prob}{\mathbb P}
\newcommand{\Var}{\operatorname{Var}}

\newcommand{\data}{\mathcal D}

\newcommand{\argmax}{\operatorname*{arg\,max}}

\newcommand{\calA}{\mathcal A}

\newcommand{\figplaceholder}[2]{%
\IfFileExists{#1}{\includegraphics[width=#2\textwidth]{#1}}{%
\fbox{\begin{minipage}[c][0.22\textheight][c]{#2\textwidth}\centering
\small Figure placeholder\\[1mm]
\scriptsize Put the corresponding PNG in the \texttt{figures/} folder.
\end{minipage}}}}

\title{Predictive Thompson Sampling: Asymptotically Valid Inference via Principled Regularisation}
\author{
Simone Cuonzo$^{1,2,*}$
, Stef Baas$^{2}$, Nina Deliu$^{1,2,*, \S}$,
and Sofia S Villar$^{2,\S}$\\[0.2cm]
$^{1}$MEMOTEF Department, Sapienza University of Rome, Rome, Italy\\
$^{2}$MRC Biostatistics Unit, University of Cambridge, Cambridge, UK\\
$^{\S}$These authors have jointly supervised this work\\
$^{*}$Correspondence to: \url{simone.cuonzo@uniroma1.it}, \url{nina.deliu@uniroma1.it}
}
\begin{document}
\maketitle

\begin{abstract}
While Thompson sampling (TS) enjoys near-optimal regret guarantees useful in machine learning applications, repurposing it for clinical trials undermines post-trial statistical inference. TS concentrates randomization probabilities around 0 and 1 under the null of no treatment effect and starves inferior arms under the alternative. Its allocation proportions therefore fail to converge to an interior constant in $(0,1)$, invalidating classical asymptotic inference and causing Type I error inflation and power loss, whereas existing regularisations rely on ad-hoc tuning or post-hoc reweighting. We propose $h$-sample predictive TS, $\mathrm{PTS}(h)$, a principled Bayesian strategy that compares arms via $h$ future outcomes drawn from their posterior predictive distributions. We establish theoretical guarantees showing its regularisation principle via a variance decomposition in an epistemic and an aleatoric component. We show that the latter decays at rate $1/h$, interpolating from balanced randomisation under the null ($h=1$) to TS ($h \to \infty$), and ensures limiting allocations in $(0,1)$ for any finite $h$, restoring consistency and asymptotic normality of maximum likelihood estimators. A simulation study illustrates how $\mathrm{PTS}(h)$ controls error rates and balances statistical power with participant benefit.


\end{abstract}


\section{Introduction} \label{sec:intro} 

Thompson sampling (TS) was introduced by \citet{thompson1933} as a solution for sequential clinical trials, assigning participants to arms via a monotone function of the posterior probability that one is superior. Decades later, the same rule was recast in machine learning (ML) as a solution to the multi-armed bandit 
problem~\citep{lattimore2020bandit}, and the two literatures have developed largely in parallel ever since. On the ML side, TS has been equipped with near-optimal regret guarantees~\citep{agrawal2013, korda2013thompson} and has achieved an uptake far exceeding the one it has ever enjoyed in the field where it was originally proposed~\citep[see e.g.,][]{villar2015, deliu2025}. Despite controversies (\cite{thall2007}), TS and its regularised variants remain the most widely used (Bayesian) response-adaptive randomization 
methods in clinical trials~\citep{robertson2023, pin_2025_17824729}.
 
TS is a Bayesian strategy that allocates arms based on their posterior probability of achieving the largest mean outcome, on average. To formalize this, consider a stochastic bandit~\citep{lattimore2020bandit} over a discrete set of arms $\calA=\{1,\ldots,K\}$, where each arm $k$ has an outcome distribution $\mathcal P_{\theta_k}$, with unknown parameter $\theta_k$ and mean $\mu(\theta_k)=\E_{Y\sim \mathcal P_{\theta_k}}[Y]$. At round $t \in \mathbb N$, assigning arm $A_t\in\calA$ produces an  outcome $Y_t\mid\{A_t = k\}\sim \mathcal P_{\theta_k}$ that is conditionally independent of earlier rounds given the history of information available prior to $t$, say $\data_{t-1}=\{(A_\tau,Y_\tau)\!:\tau=1,\ldots,t-1\}$. Generalising the Bernoulli rule of \citet{thompson1933}, TS is defined by
\begin{align} \label{eq: STS}
\pi^{\mathrm{TS}}_{k,t}:=\Prob\left(A_t=k\mid\data_{t-1}\right)=\Prob\left(\mu(\theta_{k})=\max_{j\in\calA}\mu(\theta_{j})\mid\data_{t-1}\right),\quad k \in \calA,\quad t\in\mathbb{N}.
\end{align}

\begin{figure}[h]
\centering
\includegraphics[width=\textwidth]{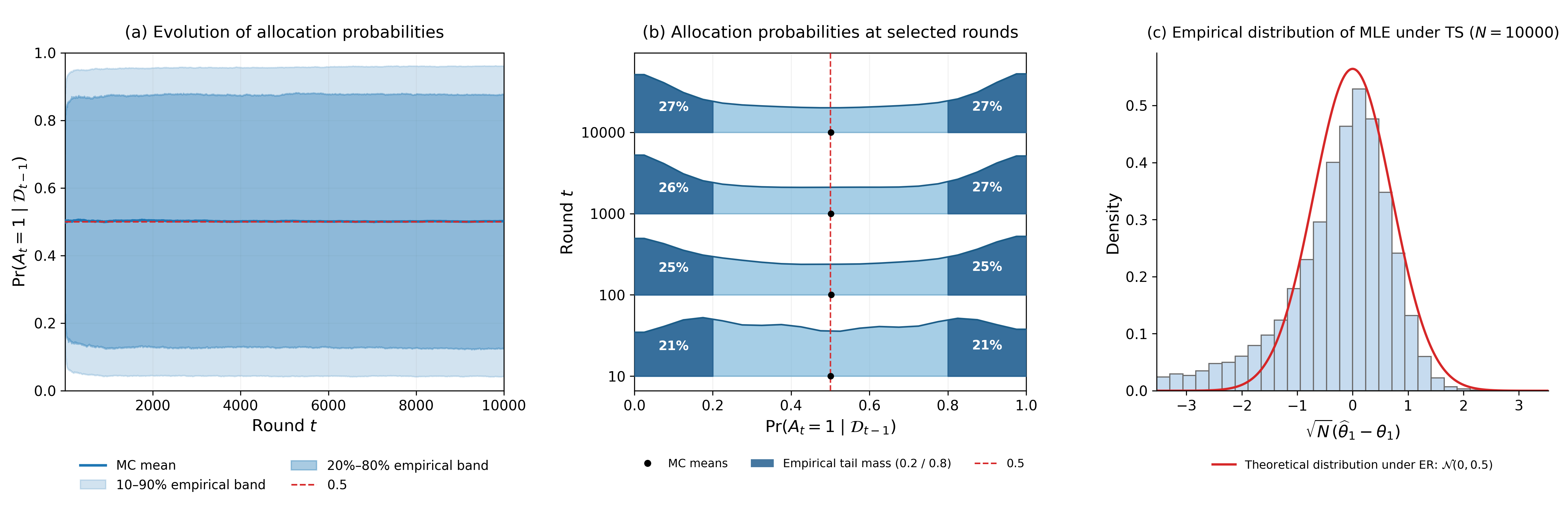}
\caption{Pathological behaviour of TS under the null $H_0:\theta_1=\theta_2=0.5$ in a two-arm Bernoulli trial. 
(a) Temporal evolution of the empirical allocation probabilities
$\hat{\pi}_{1,t}^{\mathrm{TS}}$, with Monte Carlo (MC) mean and selected percentile bands.
(b) Empirical distributions of $\hat{\pi}_{1,t}^{\mathrm{TS}}$
at selected rounds, with MC means and tail probabilities.
(c) Empirical distribution of the rescaled arm~1 MLE $\hat\theta_1$ at $N=10,000$ rounds.
Results are based on $M=10,000$ MC runs.
}
\label{fig:STS_problem}
\end{figure}

This policy is intuitive and straightforward to implement whenever $\pi^{\mathrm{TS}}_{k,t}$ can be evaluated exactly~\citep[see e.g.,][]{kaddaj2026thompson} or posterior sampling is tractable. In practice, TS is typically executed sequentially without ever computing the probability in Eq.~\eqref{eq: STS} (which largely
explains its popularity in ML): at round $t$, one draws $\widetilde\theta_{k,t}\sim p(\theta_k\mid\data_{t-1})$ for each arm $k \in \cal A$, and assigns the participant to $A_t\in\argmax_{k\in\calA}\mu(\widetilde\theta_{k,t})$ (Table~\ref{tab:algorithm_comparison}). Despite its appeal, TS has seen limited uptake in clinical trials due to ongoing concerns regarding type I error rate inflation \citep[see][for a review]{robertson2023}, concerns that are secondary in ML, where null regimes $H_0$ of no treatment effect matter less than regret minimization. As documented in the literature~\citep{thall2007,zhang2020, kalvit2021, robertson2023, deliu_multinomial_2024, deliu2025}, TS often induces severe imbalances towards {\it one} arm, even when arms are equal or worse, when it is inferior. For example, in a two-arm Bernoulli trial with $N = 1000$ rounds or more, under $H_0:\theta_1=\theta_2=0.5$, TS allocates $>80$\% of participants to a single arm more than $50\%$ of the time, reflecting a U-shaped distribution (Figure~\ref{fig:STS_problem}(b)). These risks, which peak precisely when the treatment effect is zero, can easily be misread as spurious evidence of arm superiority.

Because TS matches probabilities on the (latent) parameter scale rather than on the observation itself, $\pi_{k,t}^{\mathrm{TS}}$ inherits the sampling variability of the parameters. With no outcome-level noise to regularise it, an arbitrarily small difference between posterior means is often resolved into a near-deterministic allocation, with randomisation probabilities polarised toward zero or one by chance~\citep[see e.g.,][]{zhang2020, kalvit2021, deliu_multinomial_2024} and the illustrative example in Figure~\ref{fig:STS_problem}(b). Crucially, this polarisation causes severe inferential pathologies: under $H_0$, probabilities collapse toward 0 or 1 in finite samples invalidating standard tests and inflating Type I error~\citep{villar2015, robertson2023, deliu2025}, while under the alternative $H_1$ of a unique optimal arm, rapid convergence to 1 starves the inferior arm, leading to substantial power loss. Under both hypotheses, these extreme sample imbalances degrade treatment effect estimation and render standard post-trial asymptotic inference invalid.

This paper proposes a new rule that, instead of comparing arms via latent mean parameters, looks at the posterior predictive distribution of a future participant's outcome given the accrued history~\citep[see][for a related viewpoint]{giovagnoli2025}. We formalise and extend this idea via \emph{$h$-sample predictive} TS, $\mathrm{PTS}(h)$, where $h \geq 1$ specifies how many hypothetical future outcomes are averaged in the comparison. In Section~\ref{sec:general}, we show that the variance of this predictive score decomposes into a fixed epistemic term and an aleatoric term decaying at rate $1/h$: at $h=1$ (the single-participant predictive rule), outcome noise acts as the strongest regulariser, while as $h \to \infty$ this noise vanishes and TS is recovered. For any finite $h$, limiting allocations remain strictly inside $(0,1)$, a property that enables valid asymptotic inference for the proposed rule (as posited by Theorem~3.1 in \citet{hurosenberger2006}).  TS fails this condition in two different ways. Under the alternative $H_1$, $\pi_{k,t}^{\mathrm{TS}} \to 1$ and so does the allocation proportion for the best arm, so the limit lies on the boundary and the Fisher information matrix is singular for the inferior arms. Under $H_0$, the issue is the \emph{random} nature of the allocation probabilities $\pi^{\text{TS}}_{k,t}$ (see Figure \ref{fig:STS_problem}(a)), which do not converge to a constant, making the classical asymptotic inference based on the central limit theorem challenging for TS (see Figure \ref{fig:STS_problem}(c)).

Existing fixes proposed in the ML literature either reweight inference post hoc or those coming from the clinical trials literature stabilise allocations heuristically. Post-hoc adjustments such as inverse probability weighting remove bias~\citep{bowden2017unbiased} but leave non-normal limits, while adaptive weighting~\citep{hadad2021} restores normality at the cost of participant benefit and power~\citep{deliu2025}. Conversely, the clinical trials regularisation heuristics, e.g., using probability clipping~\citep{du2018}, tuning parameters~\citep{thall2007}, and control-protecting tuning functions~\citep{trippa2012, ventz2019}, effectively curb early imbalance, yet rely on ad hoc, simulation-calibrated hyperparameters and leave limiting proportions uncharacterised (e.g., $c = t/(2N)$ in \citealp{thall2007} only delays polarisation, as shown in Figure \ref{fig:allocation_probabilities}). $\mathrm{PTS}(h)$ formalises this clinical trial intuition within a principled Bayesian framework, replacing ad-hoc regularisation with an interpretable look-ahead horizon $h$ that guarantees an interior constant limit $\brho^{(h)} \in (0,1)^K$ ensuring valid asymptotic likelihood-based inference.

The remainder of this paper is organised as follows. Section~\ref{sec:general} formalises $\mathrm{PTS}(h)$ and its conjugate examples; Section~\ref{sec: asymp} establishes the asymptotic theory; Section~\ref{sec:simulation_study} reports simulation results under $H_0$ and $H_1$; and Section~\ref{sec: discuss} concludes with potential extensions.

\section{Predictive Thompson sampling}
\label{sec:general}
Rather than comparing arms on the scale of (latent) parameters $\mu(\theta_k)$, $\mathrm{PTS}(h)$ compares them directly on the scale of (observable) outcomes through their posterior predictive distributions. Given the accrued history $\mathcal{D}_{t-1} = \{(A_{\tau}, Y_{\tau})\}_{\tau=1}^{t-1}$, the posterior predictive distribution of a hypothetical future outcome $\tilde{Y}_{k,t}$ under an arm $k \in \mathcal{A}$ marginalises over parameter uncertainty, 
\begin{equation}
p(\tilde{y} \mid \mathcal{D}_{t-1}, A_t = k) = \int \mathcal{P}_{\theta_k}(\tilde{y}) \, p(\theta_k \mid \mathcal{D}_{t-1}) \, \mathrm{d}\theta_k.
\label{eq:posterior_predictive}
\end{equation}
To evaluate arm performance over an operational horizon of $h \ge 1$ future participants, we draw $h$ independent and identically distributed (iid) hypothetical outcomes from their predictive distribution, $\tilde{Y}_{k,t}^{(1)}, \dots, \tilde{Y}_{k,t}^{(h)} \stackrel{\mathrm{iid}}{\sim} p(\cdot \mid \mathcal{D}_{t-1}, A_t = k)$, and define an average predictive score $S_{k,t}^{(h)}$ as
\begin{align} \label{eq: Score}
    S_{k,t}^{(h)} = \frac{1}{h}\sum_{\ell=1}^{h} \widetilde Y_{k,t}^{(\ell)},\quad k \in \calA,\quad t\in\mathbb{N}.
\end{align}
We then define the $\mathrm{PTS}(h)$ allocation probabilities as
\begin{equation} \label{eq: PTS}
\pi_{k,t}^{\mathrm{PTS}(h)} := \mathbb{P}(A_t = k \mid \mathcal{D}_{t-1}) 
= \mathbb{E}\!\left[\frac{\mathbb{I}\!\left(S_{k,t}^{(h)} = \max_{j \in \mathcal{A}} S_{j,t}^{(h)}\right)}{\left|\arg\max_{j \in \mathcal{A}} S_{j,t}^{(h)}\right|} \,\middle|\, \mathcal{D}_{t-1}\right], \quad k \in \mathcal{A}, \; t \in \mathbb{N},
\end{equation}
which corresponds to selecting $A_t \in \arg\max_{k \in \mathcal{A}} S_{k,t}^{(h)}$ with ties broken uniformly at random.

Operationally, $\mathrm{PTS}(h)$ can be executed via forward simulation: at each step $t$ and for each arm $k \in \mathcal{A}$, we first draw a parameter sample $\tilde{\theta}_{k,t} \sim p(\theta_k \mid \mathcal{D}_{t-1})$, simulate $h$ independent pseudo-outcomes $\tilde{Y}_{k,t}^{(\ell)} \sim \mathcal{P}_{\tilde{\theta}_{k,t}}$, and assign the incoming participant to $A_t \in \arg\max_{k \in \mathcal{A}} S_{k,t}^{(h)}$.
We note this 
is equivalent to generating the pseudo-outcomes recursively, each from the predictive distribution updated with the previously generated ones, 
as $\widetilde Y_{k,t}^{(\ell)}
\sim
p\!\left(
\cdot\mid\data_{t-1},\widetilde Y_{k,t}^{(1:\ell-1)}
\right), \ell=1,\ldots,h$, while enjoying remarkable computational advantages as it avoids the $h$ intermediate
posterior updates. The proof is straightforward by applying the procedure in Section 3(a) of \cite{deliu2026interplay}.

Table~\ref{tab:algorithm_comparison} provides a comparison between the implementation procedure of TS and PTS($h$), as well as the heuristically regularised TS of \cite{thall2007} (hereafter, TW-TS). Importantly, TS and PTS($h$) can be implemented iteratively using posterior sampling, without ever evaluating the randomisation probability $\pi_{k,t}$, whereas TW-TS requires their computation.

\begin{table}[htbp]
\centering
\footnotesize
\renewcommand{\arraystretch}{1.3}
\setlength{\tabcolsep}{4pt}

\begin{tabular}{@{}
  >{\raggedright\arraybackslash}p{0.195\linewidth} !{\color{black!20}\vrule}
  >{\raggedright\arraybackslash}p{0.215\linewidth} !{\color{black!20}\vrule}
  >{\raggedright\arraybackslash}p{0.305\linewidth} !{\color{black!20}\vrule}
  >{\raggedright\arraybackslash}p{0.215\linewidth}@{}}
\toprule
\textbf{Step}
& \textbf{TS}~\citep{thompson1933}
& \textbf{TW-TS}~\citep{thall2007}
& \textbf{PTS($h$)}~\textcolor{red}{\textbf{[This work]}}
\\
\midrule

\rowcolor{black!4}
\textbf{Posterior belief}
&
\multicolumn{3}{c}{$p(\theta_k\mid\data_{t-1}), \quad k \in \calA$}
\\
\addlinespace[3pt]

\textbf{Posterior sampling}
&
$\widetilde{\theta}_{k,t} \sim p(\theta_k\mid\data_{t-1})$ \par (one single draw) 
&
\textit{Default}: $M \gg 1$ draws for computing $\pi^{\mathrm{TS}}_{k,t}$ (unless exact)
&
$\widetilde{\theta}_{k,t} \sim p(\theta_k\mid\data_{t-1})$ \par (one single draw) 
\\
\addlinespace[3pt]

\textbf{Pseudo-outcomes}
&
---
&
---
&
$\left\{\widetilde{Y}_{k,t}^{(\ell)} \overset{\mathrm{iid}}{\sim} \mathcal P_{\widetilde{\theta}_{k,t}}\right\}_{\ell=1,\ldots,h}$
\\
\addlinespace[3pt]

\textbf{Evaluation score}
&
\multicolumn{2}{>{\centering\arraybackslash}p{0.54\linewidth} !{\color{black!20}\vrule}}{\cellcolor{black!4}$\mu(\widetilde{\theta}_{k,t})$}
&
$S_{k,t}^{(h)} = \frac{1}{h}\sum_{\ell=1}^{h} \widetilde{Y}_{k,t}^{(\ell)}$
\\
\addlinespace[3pt]

\textbf{Randomisation probability $\pi_{k,t}$}
&
Eq.~\eqref{eq: STS}: \textit{Not required for implementation$^*$}
&
Eq.~\eqref{eq: STS}: \textit{Required for implementation}
&
Eq.~\eqref{eq: PTS}: \textit{Not required for implementation$^*$}
\\
\addlinespace[3pt]

\textbf{Post-hoc regularisation}
&
---
&
$\pi^{\mathrm{TW\text{-}TS}}_{k,t} := \frac{\big(\pi^{\mathrm{TS}}_{k,t}\big)^{c_t}}{\sum_{j\in\calA}\big(\pi^{\mathrm{TS}}_{j,t}\big)^{c_t}}$,\
$c_t=\frac{t}{2N}$
&
---
\\
\addlinespace[3pt]

\textbf{Arm choice}
&
$A_t \in \argmax_{k\in\calA} \mu(\widetilde{\theta}_{k,t})$
&
$A_t \sim \pi^{\mathrm{TW\text{-}TS}}_{\cdot,t}$
&
$A_t \in \argmax_{k\in\calA} S_{k,t}^{(h)}$
\\
\addlinespace[3pt]

\rowcolor{black!4}
\textbf{Outcome}
&
\multicolumn{3}{c}{$Y_t \mid A_t \sim \mathcal P_{\theta_{A_t}}$}
\\

\rowcolor{black!4}
\textbf{Posterior update}
&
\multicolumn{3}{c}{$p(\theta_{A_t}\mid\data_{t-1}) \xrightarrow{\ Y_t\ } p(\theta_{A_t}\mid\data_t)$}
\\

\bottomrule
\end{tabular}

\vspace{2pt}
{\raggedright\scriptsize
$^{*}$~While not required for implementation, it may be required for reporting purposes (e.g., in clinical trials).\par
}
\caption{Implementation steps for TS, TW-TS, and PTS($h$); shaded cells denote shared steps.}
\label{tab:algorithm_comparison}
\end{table}

To understand why simulating on the outcome scale resolves the inferential pathologies of TS described in Section~\ref{sec:intro}, we examine the statistical properties of the predictive score $S_{k,t}^{(h)}$ as a function of the look-ahead horizon $h$. In particular, two foundational properties govern how $S_{k,t}^{(h)}$ acts as a principled regulariser.

\begin{property}[Variance regularisation via uncertainty decomposition]
\label{prop:h_moments}

Assume $\Var\left(
\mu(\widetilde\theta_{k,t})
\mid
\mathcal D_{t-1}
\right)
<\infty$
and $\E\left[
V(\widetilde\theta_{k,t})
\mid
\mathcal D_{t-1}
\right]
<\infty$, for $t \in \mathbb{N}$ and $k \in \cal A$. 
Then, we have that $\E
\left[
S_{k,t}^{(h)}
\mid
\widetilde\theta_{k,t},
\mathcal D_{t-1}
\right]
=
\mu(\widetilde\theta_{k,t})$ and 
$\Var
\left(
S_{k,t}^{(h)}
\mid
\widetilde\theta_{k,t},
\mathcal D_{t-1}
\right)
=
\frac{V(\widetilde\theta_{k,t})}{h}$, for any integer \(h\geq1\). Consequently, $\E
\left[
S_{k,t}^{(h)}
\mid
\mathcal D_{t-1}
\right]
=
\E
\left[
\mu(\widetilde\theta_{k,t})
\mid
\mathcal D_{t-1}
\right]$ and
\begin{equation}
\label{eq:h_var_decomp}
\Var
\left(
S_{k,t}^{(h)}
\mid
\mathcal D_{t-1}
\right)
=
\Var
\left(
\mu(\widetilde\theta_{k,t})
\mid
\mathcal D_{t-1}
\right)
+
\frac{1}{h}
\E
\left[
V(\widetilde\theta_{k,t})
\mid
\mathcal D_{t-1}
\right]
, \quad t \in \mathbb{N}, k \in \calA, h \geq 1,
\end{equation}
where the two variance components reflect the epistemic and aleatoric uncertainty, respectively.
\end{property}

Because the aleatoric term is strictly non-negative, the variance of the predictive score $S_{k,t}^{(h)}$ is always larger than that of the (latent) parameter mean $\mu(\tilde{\theta}_{k,t})$ used in TS, with equality only in the limit as $h\to\infty$ (or in degenerate noiseless settings). Crucially, this injected variance is largest at $h=1$, where a single pseudo-outcome provides the strongest stochastic regularisation, dampening spurious fluctuations in posterior means and pushing allocation probabilities toward equal randomisation (ER). Importantly, ER is recovered for any fixed $h$ under the null $H_0$ (as shown in the two examples below), a desirable property which is not achieved in TS.

While Property~\ref{prop:h_moments} establishes how $h$ injects outcome-level variance at any fixed horizon, it also reveals that $h$ serves as a continuous, interpretable dial to regularise the exploration-exploitation (or participant-benefit versus statistical-validity) trade-off: small values of $h$ heavily regularise the allocation rule via outcome noise, whereas larger values of $h$ progressively attenuate this noise and recover TS in the limit, as formalised below. 


\begin{property}[TS as a limiting case 
and regularising dial of $PTS(h)$]\label{prop:hpts_ts}
\label{prop:h_infinity}
Let $\widetilde Y_{k,t}^{(1)},
\widetilde Y_{k,t}^{(2)},\ldots
\overset{\mathrm{iid}}{\sim}
\mathcal P_{\widetilde\theta_{k,t}}$, with $\E_{Y\sim \mathcal P_{\widetilde\theta_{k,t}}}[|Y|]
<\infty$ almost surely, for $t \in \mathbb{N}$ and $k \in \cal A$. Then
\begin{equation*}
S_{k,t}^{(h)}
\xrightarrow[h\to\infty]{\mathrm{a.s.}}
\mu(\widetilde\theta_{k,t}),
\qquad
t \in \mathbb{N}, k \in \cal A,
\end{equation*}
which leads to the same arm choice $A_t
=
\arg\max_{k\in\mathcal A}\mu(\widetilde\theta_{k,t})$ as in TS for all sufficiently large \(h\), a.s., if $\mu(\widetilde\theta_{1,t}),\ldots,
\mu(\widetilde\theta_{K,t})$ have a unique maximizer a.s.
\end{property}
Together with Property~\ref{prop:h_moments}, this result shows that $h \in \{1, 2, \dots, \infty\}$ provides a single, generative Bayesian dial that smoothly interpolates between maximally regularised, near-balanced allocation ($h=1$) and unregularised, greedy parameter matching ($h\to\infty$), allowing practitioners to calibrate the trade-off between allocation stability for valid inference and adaptive exploitation for participant benefit. Proofs of both properties follow standard probability rules and are provided in the Supplementary Material A.   


We next illustrate these properties in conjugate Gaussian and Bernoulli models, deriving closed-form limiting allocation probabilities.
\paragraph{Example 1 (Gaussian model; known variance). }
\label{sec:gaussian}

Consider $Y_t\mid \{A_t=k,\mu_k\}\sim\mathcal N(\mu_k,\sigma^2)$, with known variance \(\sigma^2 > 0\), and prior 
$\mu_k\sim\mathcal N(m_0,v_0)$, with known mean and variance hyperparameters $m_0$ and $v_0 > 0$. Then, denoted by $v_{k,t} = \left( v_0^{-1}+\frac{N_{k,t}}{\sigma^2} \right)^{-1}$ and $m_{k,t} = v_{k,t} \left( \frac{m_0}{v_0} + \frac{X_{k,t}}{\sigma^2} \right)$, with $N_{k,t} = \sum_{\tau=1}^{t-1}\mathbf 1\{A_\tau=k\}$ and $X_{k,t} = \sum_{\tau<t}Y_\tau\mathbf 1\{A_\tau=k\}$, with $\mathbf 1$ the indicator function,
\begin{equation*}
\label{eq:gaussian_h_score}
S_{k,t}^{(h)}
\mid
\mathcal D_{t-1}
\sim
\mathcal N\left(
m_{k,t},
v_{k,t}+\frac{\sigma^2}{h}
\right),
\end{equation*}
with \(h\) defining only the aleatoric part. 
As \(h\to\infty\), $S_{k,t}^{(h)} \mid\mathcal D_{t-1}
\to
\mathcal N(m_{k,t},v_{k,t})$, recovering TS.\\
Take now for simplicity \(K=2\). Then 
$(S_{1,t}^{(h)}-S_{2,t}^{(h)})
\mid\mathcal D_{t-1}
\sim
\mathcal N\left(
m_{1,t}-m_{2,t},
v_{1,t}+v_{2,t}+\frac{2\sigma^2}{h}
\right)$ and
\begin{equation*}
\label{eq:gaussian_h_prob}
\pi_{1,t}^{\mathrm{PTS}(h)}
=
\Phi\left(
\frac{m_{1,t}-m_{2,t}}
{\sqrt{v_{1,t}+v_{2,t}+2\sigma^2/h}}
\right),
\end{equation*}
recovering TS as \(h\to\infty\). For any fixed finite integer \(h \geq 1\), if both arms are sampled infinitely often, so that \(m_{k,t}\to\mu_k\) and \(v_{k,t}\to0\), we have $\pi_{1,t}^{\mathrm{PTS}(h)}
\to
\Phi\left(
\sqrt{h}\,
\frac{\mu_1-\mu_2}{\sqrt{2}\sigma}
\right)$, that is, ER under $H_0$.  

\paragraph{Example 2 (Bernoulli model).}
Consider $Y_t\mid \{A_t=k,\theta_k\}
\sim
\operatorname{Bernoulli}(\theta_k)$ and prior 
$\theta_k\sim\operatorname{Beta}(\alpha_0,\beta_0)$, with known hyperparameters $\alpha_0 > 0,\beta_0 > 0$. Let $ R_{k,t}^{(h)} = \sum_{\ell=1}^h \widetilde Y_{k,t}^{(\ell)}$ and hence $ S_{k,t}^{(h)} = \frac{ R_{k,t}^{(h)}}{h}$. Then, denoted by $\alpha_{k,t}=\alpha_0+X_{k,t}$ and $\beta_{k,t}=\beta_0+N_{k,t}-X_{k,t}$, with $X_{k,t}$ and $N_{k,t}$ defined similarly as in Example 1, and writing \(n_{k,t}=\alpha_{k,t}+\beta_{k,t}\) and $q_{k,t}
=
\frac{\alpha_{k,t}}
{\alpha_{k,t}+\beta_{k,t}}$, we have that 
\[
R_{k,t}^{(h)}\mid\mathcal D_{t-1}
\sim
\operatorname{BetaBinomial}(h,\alpha_{k,t},\beta_{k,t}),
\]
with probability mass function $f_{k,t}^{(h)}(r) := \Prob(R_{k,t}^{(h)}=r\mid\mathcal D_{t-1}) = \binom hr \frac{ B(\alpha_{k,t}+r,\beta_{k,t}+h-r) }{ B(\alpha_{k,t},\beta_{k,t}) }$, $r=0,\ldots,h$, where \(B(\cdot,\cdot)\) denotes the Beta function, and 
with score variance decomposed as
$
\Var(S_{k,t}^{(h)}\mid\mathcal D_{t-1})
= 
q_{k,t}(1-q_{k,t})
\frac{n_{k,t}+h}{(n_{k,t}+1)h}$.\\
For \(K=2\), defining
$F_{k,t}^{(h)}(r)
=
\sum_{s=0}^{r}
f_{k,t}^{(h)}(s)$, with 
$F_{k,t}^{(h)}(-1)=0$, uniform tie-breaking gives
\begin{equation}
\label{eq:bernoulli_twoarm_prob}
\pi_{1,t}^{\mathrm{PTS}(h)}
=
\Prob(R_{1,t}^{(h)}>R_{2,t}^{(h)}\mid\mathcal D_{t-1})
+
\frac12
\Prob(R_{1,t}^{(h)}=R_{2,t}^{(h)}\mid\mathcal D_{t-1})
=
\sum_{r=0}^{h}
f_{1,t}^{(h)}(r)
\left[
F_{2,t}^{(h)}(r-1)
+
\frac12f_{2,t}^{(h)}(r)
\right],
\end{equation}
which is a value in $(0,1)$.
For example, in a one-step ahead predictive case (\(h=1\)), $\pi_{1,t}^{\mathrm{PTS}(1)}
=1/2 + 1/2 (q_{1,t}-q_{2,t})$. Hence, if both arms are sampled infinitely often, so that \(q_{k,t}\to\theta_k\), we have $\pi_{1,t}^{\mathrm{PTS}(1)}
\to
1/2+1/2(\theta_1-\theta_2)$, corresponding to ER under $H_0$. It is straightforward to verify that this holds for any finite integer $h \geq 1$.

\section{Asymptotic Validity and Inference} \label{sec: asymp}

While TS triggers pathwise polarisation that collapses allocation ratios to the boundaries $\{0, 1\}$ (under $H_1$) or fails to converge to a constant (under $H_0$), the outcome-level noise floor in $\mathrm{PTS}(h)$ guarantees that limiting allocation probabilities remain strictly interior to $(0, 1)$ for any finite $h$. This section establishes the formal asymptotic theory connecting this predictive regularisation directly to valid statistical inference.

Assume outcomes belong to a non-degenerate, one-parameter canonical exponential family with parameters $\theta_k$ for each arm~$k\in\mathcal A$, with Fisher information function~$\bm I(\cdot)$. 
Under $\text{PTS}(h)$, sampling asymptotically converges to the target allocation proportion:
$${\rho}^{(h)}_{k} = \sum_{m=1}^K\frac{1}{m}\Prob\left( S^{(h)}_{k}=\max_{j\in\calA} S^{(h)}_{j}, \big|\arg\max_{j\in\calA} S^{(h)}_{j}\big|=m\right)$$ 
where $S_k^{(h)}$ is the predictive score defined in Section~\ref{sec:general}, with ties broken uniformly at random. This sequential allocation procedure forms an instance of the doubly adaptive biased coin design $\text{DBCD}(\gamma)$ with $\gamma=0$. We require the following standard regularity assumptions.
\begin{assumption}\label{assum:interior}
  The outcome likelihood is correctly specified, and each true parameter  $\theta_k$ lies strictly in the interior of the natural parameter space $\tilde\Theta \subseteq \mathbb{R}$.
   \end{assumption}
   \begin{assumption}
For each~$k\in\mathcal{A}$, the mapping $$\bm \eta\mapsto  f^{(h)}_{k,\boldsymbol{\rho}^{(h)}}(\bm\eta) :=  \sum_{m=1}^K\frac{1}{m}\Prob\left( S^{(h)}_{k}=\max_{j\in\calA} S^{(h)}_{j}, \big|\arg\max_{j\in\calA} S^{(h)}_{j}\big|=m  \,\Big |\, \btheta=\bm \eta\right)$$ is twice continuously differentiable in a neighborhood of $\boldsymbol{\theta}$. Let~$\nabla \bm f^{(h)}_{\brho^{(h)}}(\btheta)$ be the Jacobian at~$\btheta$ with~$(\nabla \bm f^{(h)}_{\brho^{(h)}}(\btheta))_{k,\ell}=\partial f_{k,\brho^{(h)}}^{(h)}/\partial \eta_\ell\ (\btheta)$.\label{assum:differentiable}
\end{assumption}

\begin{assumption}\label{assum:prior}
Assumption 3. The prior distribution~$\Pi_0 $ assumes independence across arms, i.e., $\Pi_0 = \bigotimes_{k=1}^K \Pi_{0,k}$, where each $\Pi_{0,k}$ is supported on $\text{int}(\tilde{\Theta})$ with a strictly positive, continuously differentiable density.

\end{assumption}

Unlike TS, where an arbitrarily small difference in posterior means can drive allocation probabilities near zero, the aleatoric noise in $S_k^{(h)}$ prevents arm starvation.
 On the event $\{N_{k,\infty} < \infty\}$, the posterior distribution for arm $k$ freezes at a proper distribution on $\text{int}(\tilde{\Theta})$ while sampled arms concentrate.  Because canonical exponential family distributions share a common support and $h$ is finite, then $\lim_{t\to\infty}\pi^{\mathrm{PTS}(h)}_{k,t} > 0$ almost surely. By Lévy's conditional Borel–Cantelli lemma rules, every arm is sampled infinitely often ($N_{k,\infty} = \infty$ a.s.), yielding strong consistency of the MLE $\hat{\theta}_t \xrightarrow{\text{a.s.}} \theta$. In a similar spirit to Theorems 4.1 and 4.3 of \cite{huzhang2004}, we can then establish the following. 

\begin{theorem}\label{thm:hu_zhang2004}
Under Assumptions~\ref{assum:interior}-\ref{assum:prior}, PTS$(h)$ satisfies the following properties as $t \to \infty$:

\begin{enumerate}
    \item \textbf{Strong Consistency:} The empirical allocation proportions $\frac{\boldsymbol{N}_t}{t}$ and the MLEs $\hat{\boldsymbol{\theta}}_t = (\hat{\theta}_{t,1}, \dots, \hat{\theta}_{t,K})^\top$ are strongly consistent for their true targets. Almost surely,
    \[
        \lim_{t \to \infty} \frac{\boldsymbol{N}_{t}}{t} = \boldsymbol{\rho}^{(h)} \quad \text{and} \quad \lim_{t \to \infty} \hat{\boldsymbol{\theta}}_t = \boldsymbol{\theta}.
    \]
    
    \item \textbf{Asymptotic Normality of the MLE:} The parameter estimators satisfy a Central Limit Theorem: as $t\to\infty$
    \begin{equation}
        \sqrt{t} \left( \hat{\boldsymbol{\theta}}_t - \boldsymbol{\theta} \right)\stackrel d\to \mathcal{N}(\bm 0,  (\bm I^{(h)}(\btheta))^{-1})\label{CLT_MLE}
        \end{equation}
        with $\bm I^{(h)}(\btheta) = \mathrm{diag}(\rho^{(h)}_1 I(\theta_1), \dots, \rho^{(h)}_K I(\theta_K))$ the information matrix.
    
    \item \textbf{Joint Asymptotic Normality of Allocations:}  The sequence of empirical allocation proportions and the target allocation estimators are jointly asymptotically normal:
    \[
        \sqrt{t} 
        \begin{pmatrix} 
        \frac{\boldsymbol{N}_t}{t} - \boldsymbol{\rho}^{(h)} \\ 
        \bpi^{\mathrm{PTS}(h)}_{t} - \boldsymbol{\rho}^{(h)} 
        \end{pmatrix} 
        \xrightarrow{d} \mathcal{N} \left( 
        \bm 0, \bLambda^{(h)}\right),\quad \bLambda^{(h)}=   \begin{pmatrix} 
        \bLambda_{1}^{(h)}& \bLambda_2^{(h)}\\ 
       \bLambda_2^{(h)}& \bLambda_2^{(h)}
        \end{pmatrix},
    \]
    where $\bLambda^{(h)}_1 =2\bLambda_2^{(h)} +\mathrm{diag}(\boldsymbol{\rho}^{(h)}) - \boldsymbol{\rho}^{(h)}(\boldsymbol{\rho}^{(h)})^\top$  and $\bLambda_2^{(h)}= \nabla \bm f^{(h)}_{\brho^{(h)}}(\boldsymbol{\theta}) (\bI^{(h)}(\btheta))^{-1} (\nabla \bm f^{(h)}_{\brho^{(h)}}(\boldsymbol{\theta}))^\top$.
\end{enumerate}
\end{theorem}


Theorem~\ref{thm:hu_zhang2004} directly resolves the inferential failures of TS identified in Section 1: 

\begin{itemize}
    \item Under $H_0$: Because $\rho^{(h)} \in (0, 1)^K$ is an interior constant (e.g., $\rho^{(1)} = (1/2, 1/2)$ for $K=2$), allocation ratios do not polarize along U-shaped trajectories (Figure \ref{fig:STS_problem}). This restores standard asymptotic normality and controls Type I error at nominal $\alpha$.

\item Under $H_1$: Because $\rho^{(h)} \in (0, 1)^K$ strictly, the inferior arm sample size grows at rate $\Theta(t)$ rather than being starved at $o(t)$. Thus, $\bm I^{(h)}(\theta)$ remains positive definite, preserving post-trial power and bounding treatment effect estimation variance.
\end{itemize}

\begin{figure}[htbp]
\centering
\includegraphics[width=0.85\textwidth]
{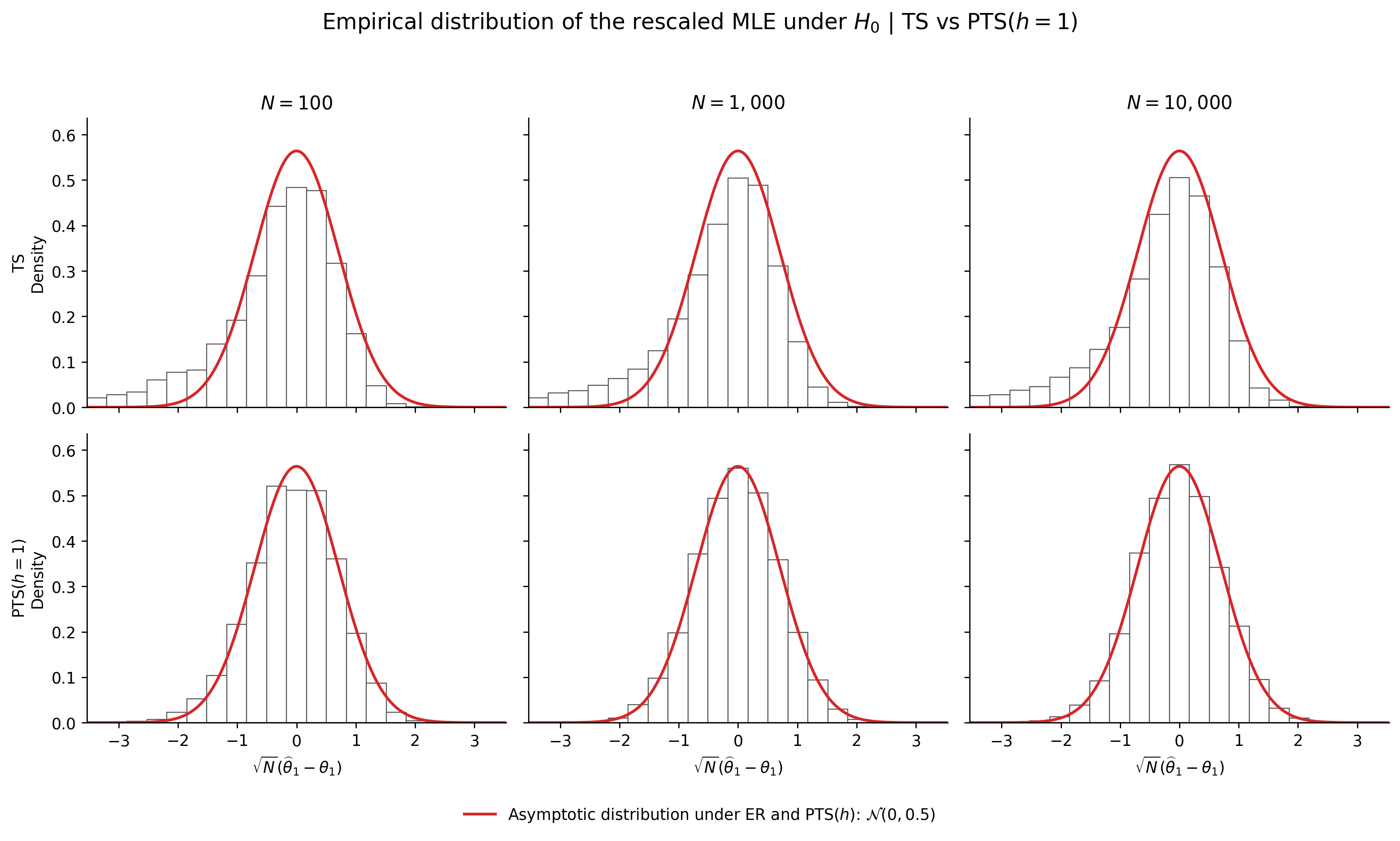}
\caption{
Empirical distributions of the MLE for arm 1 under
$H_0:\theta_1 = \theta_2 = 0.5$ for Bernoulli outcomes, comparing TS and
$\mathrm{PTS}(1)$ at $N=100,1000,10000$,
based on $10,000$ MC runs. The red curve represents the theoretical asymptotic distribution
$\mathcal{N}(0,0.5)$ established in Theorem~\ref{thm:hu_zhang2004}-2.
}
\label{fig:bernoulli_convergence}
\end{figure}

Figure~\ref{fig:bernoulli_convergence} provides numerical evidence supporting the asymptotic normality established in Theorem \ref{thm:hu_zhang2004}. For Bernoulli outcomes with success probability $\theta_k$, under $H_0$ with $\theta_1 = \theta_2 = 0.5$ and $\rho_1^{(1)} = 1/2$, the limiting distribution of the rescaled arm-1 MLE under $\text{PTS}(1)$ is $\mathcal{N}(0, 0.5)$. As $N$ increases, the empirical distribution under $\text{PTS}(1)$ closely approaches this theoretical limit. In contrast, under TS, the distribution remains markedly asymmetric with a heavy left tail and an increasing proportion of realisations escaping the normal bounds. An extended 
analysis across $h$ and outcome models is provided in Supplementary Material B.

Corollary \ref{cor:variance_scaling} formalises how the look-ahead horizon $h$ governs the transition between inferential balance ($h=1$) and TS boundary behaviour ($h \to \infty$).
\begin{corollary}
\label{cor:variance_scaling}
Under the conditions of Theorem \ref{thm:hu_zhang2004}, letting~$T(\cdot)$ be the sufficient statistic function for the exponential family for each arm and $\tilde S^{(h)}_{j} = \frac{1}{h}\sum_{\ell=1}^hT(Y^{(\ell)}_j)$, we have for all~$k,j\in\mathcal A$:
    \[
      (\nabla \bm f^{(h)}_{\brho^{(h)}}(\boldsymbol{\theta}))_{k,j} = h \cdot \mathrm{Cov}\left( W_k^{(h)}, \, \tilde S^{(h)}_{j} \right),\quad W_k^{(h)}=\frac{\mathbf 1\left( S^{(h)}_{k} = \max_{i\in\mathcal{A}}  S^{(h)}_{i}\right)}{\big|\arg\max_{i\in\mathcal{A}}  S^{(h)}_{i}\big|}.
    \]
    
Let $\mathcal{A}^* = \{k \in \mathcal{A} : \mu_k(\theta_{k}) = \max_i \mu_i(\theta_{i})\}$ denote the set of optimal arms. The following results hold for a constant~$c>0$, as $h\to\infty$:
    \begin{enumerate}
        \item {\bf Exponential convergence if there is one superior arm}: If there is a single best arm~$k^*$, then~$\|\bLambda^{(h)}\|_{\infty} = O\left(h^2 e^{-ch}\right)$, $I^{(h)}_{k,k}(\btheta)=O(e^{-ch})$ for all~$k\neq k^*$, $I_{k^*,k^*}^{(h)}(\btheta)=I(\theta_{k^*})-O(e^{-ch}).$
        \item{\bf Exponential concentration on the optimal arms with diverging allocation variance if multiple arms are optimal}: If $|\mathcal{A}^*|>1$, then $|\Lambda^{(h)}_{k_1^*,k_2^*,\ell}|=\Theta({h})$ for $k^*_1, k^*_2 \in \mathcal{A}^*$, $
        \ell\in\{1,2\}$, while  $\Lambda^{(h)}_{k,j,\ell} = O\left(h^{2} e^{-ch}\right)$
        if one of~$k,j \notin \mathcal{A}^*$ for $\ell\in\{1,2\}$. $I^{(h)}_{k,k}(\btheta)=O(e^{-ch})$ for all~$k\notin\mathcal{A}^*$, $I^{(h)}_{k^*,k^*}(\btheta)=\frac1{|\mathcal{A}^*|}I(\theta_{k^*})-O(e^{-ch})$ for all~$k^*\in\mathcal{A}^*.$
    \end{enumerate}
\end{corollary}
The proof is provided in Supplementary Material A.

\section{Numerical Experiments: Allocation Trajectories and Frequentist Operating Characteristics}
\label{sec:simulation_study}

We evaluate the finite-sample behaviour of 
 \(\mathrm{PTS}(h)\) with
\(h\in\{1,10,100\}\) in a two-arm simulation study with horizon
\(N=1000\).  We benchmark $\text{PTS}(h)$ against TS, ER, and TW-TS~\citep{thall2007}, with $c_t=t/{2N}$. We report here the results for the Bernoulli model under both $H_0: \theta_1 = \theta_2 =0.5$ and $H_1: \theta_1 \neq \theta_2$, with 
\((\theta_1,\theta_2)=(0.6,0.5)\), and defer the Gaussian setting to Supplementary material C. We use identical and weakly informative priors, $\theta_k\sim\operatorname{Beta}(1,1)$, for $k \in \cal A$, initialised with one burn-in observation per arm. 

\begin{figure}[h]
\centering
\includegraphics[width=\textwidth]{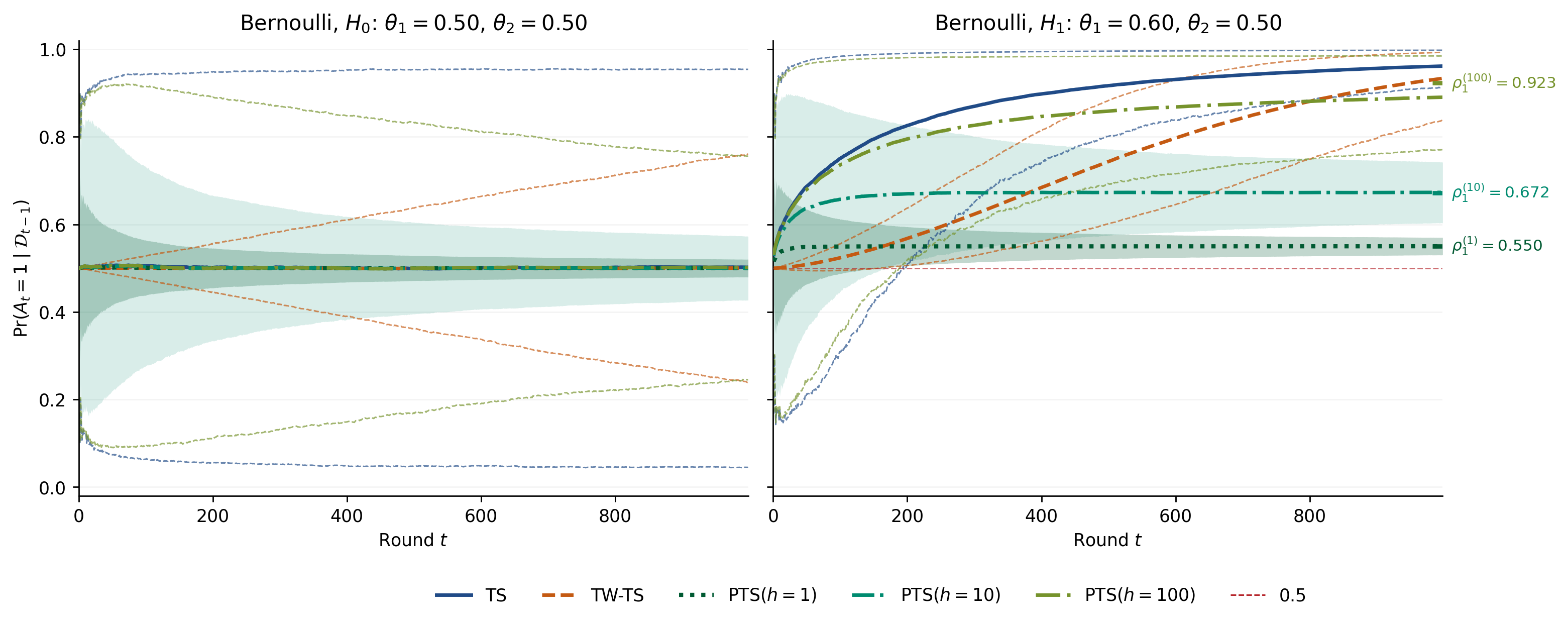}
\caption{
(a) Empirical evolution of arm~1 allocation probabilities under $H_0:\theta_1=\theta_2=0.5$;
(b) corresponding evolution under $H_1:(\theta_1,\theta_2)=(0.6,0.5)$.
Results are averaged across $M=10,000$ MC runs, with shaded regions indicating pointwise $10\%$--$90\%$ empirical quantile bands.
}
\label{fig:allocation_probabilities}
\end{figure}

Figure~\ref{fig:allocation_probabilities} reports the MC mean across $M=10,000$ independent replications and
the pointwise \(10\%\)--\(90\%\) quantile band of arm 1 allocation probabilities \(\pi_{1,t} = \Pr(A_t=1\mid\mathcal D_{t-1})\) over time. Under \(H_0\), although every rule maintains an average allocation close to $1/2$, cross-trial dispersion differs sharply. Relative to the boundary polarisation of TS (Section \ref{sec:intro}), $\text{PTS}(h)$ progressively contracts trajectory dispersion as $h$ decreases, with $\text{PTS}(1)$ concentrating tightly around $1/2$ throughout the horizon. TW-TS initially behaves similarly to balanced randomisation, but its quantile band widens steadily as $c_t \to 1/2$, failing to stabilise around a constant limit and thus violating the regularity conditions of Theorem 3.1 in \cite{hurosenberger2006}. Under $H_1$, $\text{PTS}(h)$ shifts allocation toward the superior arm, more aggressively for larger $h$, while keeping its trajectories strictly interior to $(0, 1)$ rather than collapsing onto the boundaries as in TS, in agreement with Eq.~\eqref{eq:bernoulli_twoarm_prob} and Theorem \ref{thm:hu_zhang2004}. 

\begin{figure}[htbp]
\centering
\includegraphics[width=\textwidth]
{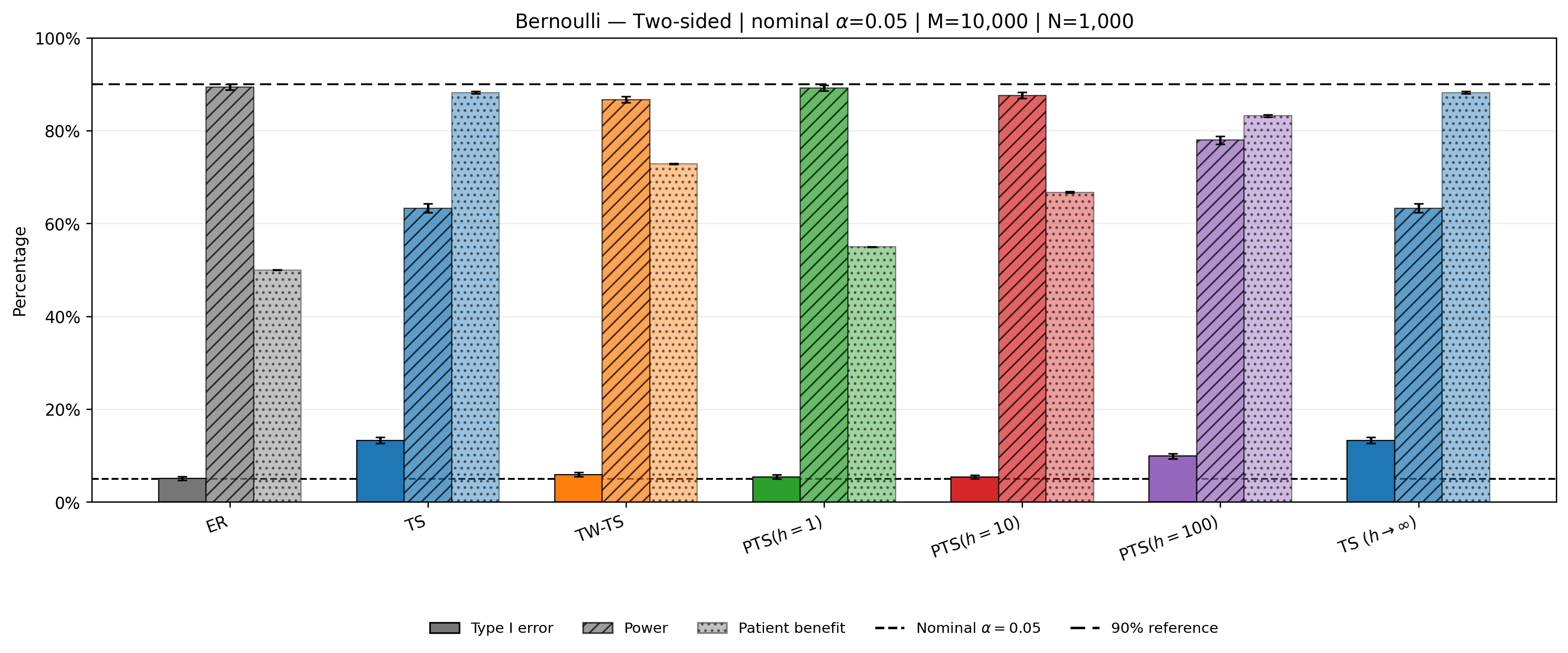}
\caption{
Empirical Type I error, power, and participant benefit for Bernoulli outcomes under a two-sided test ($M = 10{,}000$ MC runs), with 95\% CI and dashed reference lines at 5\% and 90\%.
}
\label{fig:operating_characteristics_grouped_two_sided}
\end{figure}

Figure \ref{fig:operating_characteristics_grouped_two_sided} translates these allocation dynamics into frequentist operating characteristics, empirical Type I error, statistical power, and participant benefit (the mean proportion of participants assigned to the superior arm under $H_1$), confirming the finite-sample implications of Theorem \ref{thm:hu_zhang2004}. Because TS drives allocation proportions toward the boundaries, it severely inflates Type I error under $H_0$ and suffers pronounced power loss under $H_1$ due to control-arm starvation. By keeping limiting allocations strictly interior, $\text{PTS}(h)$ restores valid inference while allowing practitioners to govern the efficiency–benefit trade-off through $h$. Notably, $\text{PTS}(h=1)$ is empirically Pareto-dominant over ER: it preserves nominal Type I error and equivalent statistical power (matching ER within MC error) while strictly improving participant benefit by roughly five percentage points ($54.9\%$ vs. $50.0\%$ allocated to the superior arm). 
Increasing $h$ yields further gains in participant benefit at the cost of lower power and higher Type I error, smoothly approaching TS as $h \to \infty$. While TW-TS achieves an intermediate operating profile, it relies on heuristic regularisation and lacks the formal asymptotic guarantees of finite-$h$ $\text{PTS}(h)$. Supplementary Material C reports full one- and two-sided tests operating characteristics for Gaussian outcomes, including information-weighted allocation.

\section{Discussion}
\label{sec: discuss}

TS excels at minimising regret and enhancing participant benefit, yet its reliance on latent-parameter comparisons complicates both practical implementation, often requiring ad-hoc clipping or simulation, calibrated constants for post-trial inference. We addressed this tension with $\text{PTS}(h)$, a predictive alternative built on a simple principle: adapting on outcome-level noise rather than parameter uncertainty alone. By comparing arms through $h$ simulated future outcomes, $\text{PTS}(h)$ retains the implementation ease of forward posterior sampling while guaranteeing interior limiting allocation probabilities in $(0, 1)$ across canonical exponential-family models. This directly satisfies Theorem 3.1 of \cite{hurosenberger2006}, recovering nominal Type I error and bounding power loss while letting practitioners calibrate the trade-off between inferential validity and regret (or participant-benefit) gains through $h$. 

Several limitations delimit what has been established. First, the closed-form allocation expressions in Section \ref{sec:general} only cover two conjugate models for $K = 2$ arms. Second, Theorem \ref{thm:hu_zhang2004} is asymptotic; in smaller trials enrolling a few hundred participants, exact or randomisation-based procedures remain preferable \citep{baas2025, deliu2025}. Third, because predictive scores depend on outcome dispersion, misspecifying the outcome variance affects $\text{PTS}(h)$ in ways that do not arise under TS. 

The predictive formulation extends naturally to contextual and non-stationary bandits, as well as to delayed outcomes, a pervasive feature of clinical trials where pending responses are directly imputed by the posterior predictive distribution. A further extension involves temporally dependent outcomes given $\theta_k$, where forward simulation must propagate a dependent trajectory $\tilde{Y}_{k,t}^{(\ell)} \sim p(y \mid \tilde{\theta}_{k,t}, \mathcal{D}_{t-1}, \tilde{Y}_{k,t}^{(1:\ell-1)})$ ($\ell = 1, \dots, h$) rather than conditionally independent draws. Positive dependence retains additional outcome-level noise and regularises more strongly, though establishing convergence and interior limits under stationarity and ergodicity assumptions remains open for future research.

\bibliographystyle{plainnat}
\bibliography{bib}

\newpage
\appendix

\section{Proofs of Theoretical Results}
\subsection*{Proof of Property 1}
\label{app:proof_h_moments}
\begin{proof}
Conditional on $\widetilde\theta_{k,t}$ and $\mathcal D_{t-1}$,
the pseudo-outcomes $\widetilde Y_{k,t}^{(1)},\ldots,\widetilde Y_{k,t}^{(h)}$
are independent and identically distributed with mean
$\mu(\widetilde\theta_{k,t})$ and variance
$V(\widetilde\theta_{k,t})$. Hence, $\E[S_{k,t}^{(h)}\mid\widetilde\theta_{k,t},\mathcal D_{t-1}]
=\mu(\widetilde\theta_{k,t})$ and $\Var(S_{k,t}^{(h)}\mid\widetilde\theta_{k,t},\mathcal D_{t-1})
=\frac{V(\widetilde\theta_{k,t})}{h}$.
Taking expectations conditional on $\mathcal D_{t-1}$ and
applying the tower property yields
$$\E[S_{k,t}^{(h)}\mid\mathcal D_{t-1}]=
\E\left[
\E[S_{k,t}^{(h)}\mid\widetilde\theta_{k,t},\mathcal D_{t-1}]
\mid\mathcal D_{t-1}
\right]=
\E[\mu(\widetilde\theta_{k,t})\mid\mathcal D_{t-1}].$$
Similarly, by the law of total variance,
\begin{align*}
\Var(S_{k,t}^{(h)}\mid\mathcal D_{t-1})
&=
\Var\left(
\E[S_{k,t}^{(h)}\mid\widetilde\theta_{k,t},\mathcal D_{t-1}]
\mid\mathcal D_{t-1}
\right)+
\E\left[
\Var(S_{k,t}^{(h)}\mid\widetilde\theta_{k,t},\mathcal D_{t-1}]
\mid\mathcal D_{t-1}
\right]\\
&=
\Var(\mu(\widetilde\theta_{k,t})\mid\mathcal D_{t-1})
+\frac{1}{h}
\E[V(\widetilde\theta_{k,t})\mid\mathcal D_{t-1}],
\end{align*}
which establishes the result.
\end{proof}
\subsection*{Proof of Property 2}
\label{app:proof_h_infinity}
\begin{proof}We couple $\mathrm{PTS}(h)$ and TS by using the
same posterior draws $\widetilde\theta_{k,t}$ for each arm $k$.
Conditional on
$\widetilde\theta_{k,t}$ and $\mathcal D_{t-1}$,
the pseudo-outcomes $\widetilde Y_{k,t}^{(1)},
\widetilde Y_{k,t}^{(2)},\ldots$ are iid\
from $\mathcal P_{\widetilde\theta_{k,t}}$ with finite
absolute mean almost surely. Hence, by the
strong law of large numbers, $S_{k,t}^{(h)}
=\frac1h\sum_{\ell=1}^{h}\widetilde Y_{k,t}^{(\ell)}
\xrightarrow[h\to\infty]{\mathrm{a.s.}}
\mu(\widetilde\theta_{k,t})$. Since $K<\infty$, convergence holds simultaneously
for all arms almost surely, implying $\max_{k\in\mathcal A}
\left| 
S_{k,t}^{(h)}-\mu(\widetilde\theta_{k,t})
\right|
\xrightarrow[h\to\infty]{\mathrm{a.s.}}0$. Suppose that the posterior-sampled means have
a unique maximizer
$k_t^\star=\arg\max_{k\in\mathcal A}
\mu(\widetilde\theta_{k,t})$, and define $\delta_t=
\mu(\widetilde\theta_{k_t^\star,t})
-\max_{j\neq k_t^\star}
\mu(\widetilde\theta_{j,t})>0$. By simultaneous almost-sure convergence,
there exists an almost surely finite $h_0$
such that, for every $h\geq h_0$, $\max_{k\in\mathcal A}
\left|
S_{k,t}^{(h)}-\mu(\widetilde\theta_{k,t})
\right|<\frac{\delta_t}{3}$. Consequently, for every $j\neq k_t^\star$, $S_{k_t^\star,t}^{(h)}-S_{j,t}^{(h)}
>
\mu(\widetilde\theta_{k_t^\star,t})
-\mu(\widetilde\theta_{j,t})
-\frac{2\delta_t}{3}
\geq\frac{\delta_t}{3}>0$. Therefore,
$A_t^{\mathrm{PTS}(h)}=k_t^\star=A_t^{\mathrm{TS}}$
for all sufficiently large $h$, almost surely.
\end{proof}

\subsection*{Proof of Corollary 1}

\begin{proof}
Let $\mathcal{L}^{(h)}(\bm y^{(h)} \mid \boldsymbol{\theta})$ denote the joint density (or probability mass function) of~$\bm Y^{(h)} = (Y_i^{(\ell)})_{i\in\mathcal{A},\,1\le \ell\le h}$ with respect to the dominating product measure $\nu^{(h)}$ coming from the exponential family. Because the arms are independent and belong to a one-parameter canonical exponential family with sufficient statistic $T(\cdot)$ and mean $\tilde\mu(\theta_j) := \mathbb{E}_{\theta_j}[T(Y_j)]$, the score function for arm~$j$ is given by
\[
    \nabla_{\theta_j} \log \mathcal{L}^{(h)}(\bm y^{(h)} \mid \boldsymbol{\theta}) = h \left( \tilde s_j^{(h)} - \tilde\mu(\theta_j) \right), \qquad \tilde s_j^{(h)} := \frac{1}{h}\sum_{\ell=1}^h T(y_j^{(\ell)}).
\]
Writing $w_k(\bm s^{(h)}) = \mathbf{1}\!\left( s^{(h)}_{k} = \max_{i\in\mathcal{A}} s^{(h)}_{i}\right) / \big|\arg\max_{i\in\mathcal{A}} s^{(h)}_{i}\big|$ so that $W_k^{(h)} = w_k(\bm S^{(h)})$, differentiating $f^{(h)}_{k,\brho^{(h)}}(\boldsymbol{\theta}) = \mathbb{E}_{\boldsymbol{\theta}}[W_k^{(h)}]$ under the integral sign yields
\begin{align*}
    \big(\nabla \bm f^{(h)}_{\brho^{(h)}}(\boldsymbol{\theta})\big)_{k,j}
    &= \int w_k(\bm s^{(h)}) \, \nabla_{\theta_j} \mathcal{L}^{(h)}(\bm y^{(h)} \mid \boldsymbol{\theta}) \, \nu^{(h)}(d\bm y^{(h)}) = \mathbb{E}_{\boldsymbol{\theta}}\!\left[ W_k^{(h)} \cdot h \left( \tilde S_{j}^{(h)} - \tilde\mu(\theta_j) \right) \right].
\end{align*}
Since $\mathbb{E}_{\boldsymbol{\theta}}[h(\tilde S_{j}^{(h)} - \tilde\mu(\theta_j))] = 0$, we obtain $\big(\nabla \bm f^{(h)}_{\brho^{(h)}}(\boldsymbol{\theta})\big)_{k,j} = h \cdot \mathrm{Cov}\!\left( W_k^{(h)}, \, \tilde S_{j}^{(h)} \right)$.

Let $\mathcal{A}_{\mathrm{sub}} = \mathcal{A} \setminus \mathcal{A}^*$ be the set of strictly suboptimal arms and fix any optimal arm $a^* \in \mathcal{A}^*$. For each $k \in \mathcal{A}_{\mathrm{sub}}$, let $B_k := \{S_k^{(h)} = \max_{i \in \mathcal{A}} S_i^{(h)}\}$. Since $W_k^{(h)} \le \mathbf{1}(B_k)$ and $B_k \subseteq \{S_k^{(h)} - S_{a^*}^{(h)} \ge 0\}$, we have $\rho_k^{(h)} \le \mathbb{P}(B_k) \le \mathbb{P}(S_k^{(h)} - S_{a^*}^{(h)} \ge 0)$. Because $Y_k^{(\ell)}$ and $Y_{a^*}^{(\ell)}$ are independent with finite moment-generating functions in a neighborhood of $0$ and $\mathbb{E}[Y_k^{(\ell)} - Y_{a^*}^{(\ell)}] = \mu(\theta_k) - \mu(\theta_{a^*}) < 0$, Chernoff's bound applied to the i.i.d.\ differences $Y_k^{(\ell)} - Y_{a^*}^{(\ell)}$ yields a rate $c_k > 0$ such that
\[
    \rho_k^{(h)} \le \mathbb{P}(B_k) \le e^{-h c_k} \qquad \text{for each } k \in \mathcal{A}_{\mathrm{sub}}.
\]
Similarly, since $E := \{\max_{a \in \mathcal{A}^*} S_{a}^{(h)} \leq \max_{l \in \mathcal{A}_{\mathrm{sub}}} S_{l}^{(h)}\} \subseteq \bigcup_{l \in \mathcal{A}_{\mathrm{sub}}} \{S_l^{(h)} - S_{a^*}^{(h)} \ge 0\}$, a union bound gives $\mathbb{P}(E) \leq \sum_{l \in \mathcal{A}_{\mathrm{sub}}} e^{-h c_l} \le |\mathcal{A}_{\mathrm{sub}}|\, e^{-h c_{\min}}$, where $c_{\min} := \min_{l \in \mathcal{A}_{\mathrm{sub}}} c_l > 0$.

We bound $\big|(\nabla \bm f^{(h)}_{\brho^{(h)}}(\boldsymbol{\theta}))_{k,j}\big|$ in two regimes:
\begin{enumerate}
    \item \emph{Suboptimal column $j \in \mathcal{A}_{\mathrm{sub}}$ (for any $k \in \mathcal{A}$):} Define the leave-$j$-out tie-broken win indicator $W_{k,-j}^{(h)}$ as
    $$W_{k,-j}^{(h)}=\begin{cases}0\quad&\text{if $k=j$,}\\
    \mathbf{1}\!\left(S_k^{(h)} = \max_{a \in \mathcal{A}\setminus\{j\}} S_a^{(h)}\right) / \big|\arg\max_{a \in \mathcal{A}\setminus\{j\}} S_a^{(h)}\big|&\text{if $k \neq j$}.
    \end{cases}$$  Since $W_{k,-j}^{(h)}$ is independent of $\tilde S_j^{(h)}$, $\mathrm{Cov}(W_{k,-j}^{(h)}, \tilde S_j^{(h)}) = 0$. Moreover, $W_k^{(h)}$ can differ from $W_{k,-j}^{(h)}$ only on $B_j := \big\{S_j^{(h)} = \max_{a\in\mathcal{A}} S_a^{(h)}\big\}$, which satisfies $\mathbb{P}(B_j) \le K\mathbb{E}_{\boldsymbol{\theta}}[W_j^{(h)}] = K\rho_j^{(h)}$, and $|W_k^{(h)} - W_{k,-j}^{(h)}| \le \mathbf{1}(B_j)$. Because $\theta_j \in \mathrm{int}(\tilde\Theta)$, $\tilde S_j^{(h)}$ has finite third moment with $\mathbb{E}[|\tilde S_j^{(h)} - \tilde\mu(\theta_j)|^3] = O(h^{-3/2})$. Applying H\"older's inequality with exponents $3/2$ and $3$ gives
    \begin{align*}
        \big|\big(\nabla \bm f^{(h)}_{\brho^{(h)}}(\boldsymbol{\theta})\big)_{k,j}\big|
        &= h \big|\mathrm{Cov}\!\left(W_k^{(h)} - W_{k,-j}^{(h)}, \, \tilde S_j^{(h)}\right)\big|
        \le h\,\mathbb{E}\!\left[\mathbf{1}(B_j)\big|\tilde S_j^{(h)} - \tilde\mu(\theta_j)\big|\right] \\
        &\le h \big(\mathbb{P}(B_j)\big)^{2/3} \Big(\mathbb{E}\big[\big|\tilde S_j^{(h)} - \tilde\mu(\theta_j)\big|^3\big]\Big)^{1/3}
        = O\!\left(h^{1/2} (\rho_j^{(h)})^{2/3}\right).
    \end{align*}

    \item \emph{Optimal column $j \in \mathcal{A}^*$ when either $k \in \mathcal{A}_{\mathrm{sub}}$ or $\mathcal{A}^* = \{k\}$:} Define
    \[
        W'_k := \mathbf{1}(k \in \mathcal{A}^*) \frac{\mathbf{1}\!\left(S_k^{(h)} = \max_{a\in\mathcal{A}^*} S_a^{(h)}\right)}{\big|\arg\max_{a\in\mathcal{A}^*} S_a^{(h)}\big|}.
    \]
    If $k \in \mathcal{A}_{\mathrm{sub}}$, then $W'_k \equiv 0$; if $\mathcal{A}^* = \{k\}$, then $W'_k \equiv 1$. In both cases $W'_k$ is deterministic, so $\mathrm{Cov}(W'_k, \tilde S_j^{(h)}) = 0$. Furthermore, $|W_k^{(h)} - W'_k| \le \mathbf{1}(E)$ and $\mathrm{Var}(\tilde S_j^{(h)}) = I(\theta_j)/h$. By the Cauchy--Schwarz inequality,
    \begin{align*}
        \big|\big(\nabla \bm f^{(h)}_{\brho^{(h)}}(\boldsymbol{\theta})\big)_{k,j}\big|
        &= h \big|\mathrm{Cov}\!\left(W_k^{(h)} - W'_k, \, \tilde S_j^{(h)}\right)\big|
        \le h\,\mathbb{E}\!\left[\mathbf{1}(E)\big|\tilde S_j^{(h)} - \tilde\mu(\theta_j)\big|\right] \\
        &\le h\sqrt{\mathbb{P}(E)\,\mathrm{Var}(\tilde S_j^{(h)})} = O\!\left(h^{1/2} e^{-h c_{\min} / 2 + o(h)}\right).
    \end{align*}
\end{enumerate}

Next, consider $|\mathcal{A}^*| > 1$ and $j,k \in \mathcal{A}^*$. Since the outcomes come from the same non-degenerate canonical exponential family with strictly monotone mean function $\mu(\cdot)$, the optimal arms share the common optimal parameter~$\theta^*$ and are therefore identically distributed with mean $\mu^*$ and variance $\sigma^2 := \mathrm{Var}_{\theta^*}(Y_j) > 0$. Standardising $Z_a^{(h)} = \sqrt{h}(S_a^{(h)} - \mu^*)/\sigma$ for $a \in \mathcal{A}^*$ and $\tilde Z_j^{(h)} = \sqrt{h}(\tilde S_j^{(h)} - \tilde\mu(\theta^*))/\sqrt{I(\theta^*)}$, we have
\[
    \big(\nabla \bm f^{(h)}_{\brho^{(h)}}(\boldsymbol{\theta})\big)_{k,j} = \sqrt{h I(\theta^*)}\,\mathrm{Cov}\!\left(W_k^{(h)}, \tilde Z_j^{(h)}\right).
\]
Because all $a \in \mathcal{A}^*$ share $\mu^*$ and $\sigma > 0$, $W'_k$ depends only on $(Z_a^{(h)})_{a \in \mathcal{A}^*}$ via $W'_k = g_k\big((Z_a^{(h)})_{a\in\mathcal{A}^*}\big)$, where $g_k((z_a)_{a\in\mathcal{A}^*}) := \mathbf{1}(z_k = \max_{a\in\mathcal{A}^*} z_a) / |\arg\max_{a\in\mathcal{A}^*} z_a|$. By the Central Limit Theorem, $(Z_a^{(h)})_{a\in\mathcal{A}^*} \xrightarrow{d} (Z_a)_{a\in\mathcal{A}^*} \stackrel{\mathrm{i.i.d.}}{\sim} \mathcal{N}(0,1)$, and $(Z_j^{(h)}, \tilde Z_j^{(h)})$ converges jointly to a bivariate standard normal pair $(Z_j, \tilde Z_j)$ with correlation $\rho_{Y,T} = \mu'(\theta^*)/(\sigma\sqrt{I(\theta^*)}) \neq 0$ (while $\tilde Z_j$ is independent of $(Z_a)_{a \neq j}$). Since ties among $(Z_a)_{a\in\mathcal{A}^*}$ have probability zero, $g_k$ is continuous almost everywhere under the limiting law, so the continuous mapping theorem yields $(W'_k, \tilde Z_j^{(h)}) \xrightarrow{d} (W_k^\infty, \tilde Z_j)$ where $W_k^\infty := \mathbf{1}(Z_k = \max_{a\in\mathcal{A}^*} Z_a)$. Moreover, $W'_k \in [0,1]$ and $\mathbb{E}[(\tilde Z_j^{(h)})^2] = 1$ imply $\sup_{h \ge 1}\mathbb{E}[(W'_k \tilde Z_j^{(h)})^2] \le 1 < \infty$, so $\{W'_k \tilde Z_j^{(h)}\}_{h \ge 1}$ is $L^2$-bounded and hence uniformly integrable; thus $\mathrm{Cov}(W'_k, \tilde Z_j^{(h)}) = \mathbb{E}[W'_k \tilde Z_j^{(h)}] \to \mathbb{E}[W_k^\infty \tilde Z_j] = \mathrm{Cov}(W_k^\infty, \tilde Z_j)$. Transferring to $W_k^{(h)}$ via $|W_k^{(h)} - W'_k| \le \mathbf{1}(E)$ and Cauchy--Schwarz gives
\[
    \big|\mathrm{Cov}\!\left(W_k^{(h)}, \tilde Z_j^{(h)}\right) - \mathrm{Cov}\!\left(W'_k, \tilde Z_j^{(h)}\right)\big|
    = \big|\mathbb{E}\!\left[(W_k^{(h)} - W'_k)\tilde Z_j^{(h)}\right]\big|
    \le \sqrt{\mathbb{P}(E)\,\mathbb{E}\!\left[\big(\tilde Z_j^{(h)}\big)^2\right]}
    = \sqrt{\mathbb{P}(E)} \to 0,
\]
and hence $\mathrm{Cov}(W_k^{(h)}, \tilde Z_j^{(h)}) \to \mathrm{Cov}(W_k^\infty, \tilde Z_j)$. Since $\mathbb{E}[W_k^\infty Z_k] > 0$, regressing $\tilde Z_j$ on $Z_j$ gives $\big(\nabla \bm f^{(h)}_{\brho^{(h)}}(\boldsymbol{\theta})\big)_{k,k} = \alpha\sqrt{h} + o(\sqrt{h})$ with $\alpha := \sqrt{I(\theta^*)}\rho_{Y,T}\mathbb{E}[W_k^\infty Z_k] \neq 0$, while symmetry across the $|\mathcal{A}^*|$ optimal arms ($\sum_{k\in\mathcal{A}^*} W_k^\infty = 1$) gives $\big(\nabla \bm f^{(h)}_{\brho^{(h)}}(\boldsymbol{\theta})\big)_{k,j} = -\frac{\alpha}{|\mathcal{A}^*|-1}\sqrt{h} + o(\sqrt{h})$ for $k \neq j$ in $\mathcal{A}^*$.

We now evaluate $\bLambda^{(h)}_{k,j,2}$, which equals
\[
    \sum_{i\in\mathcal{A}^*} \big(\nabla \bm f^{(h)}_{\brho^{(h)}}(\boldsymbol{\theta})\big)_{k,i} \big(\nabla \bm f^{(h)}_{\brho^{(h)}}(\boldsymbol{\theta})\big)_{j,i} \big(\bI^{(h)}(\btheta)\big)^{-1}_{ii}
    + \sum_{i\in\mathcal{A}_{\mathrm{sub}}} \big(\nabla \bm f^{(h)}_{\brho^{(h)}}(\boldsymbol{\theta})\big)_{k,i} \big(\nabla \bm f^{(h)}_{\brho^{(h)}}(\boldsymbol{\theta})\big)_{j,i} \big(\bI^{(h)}(\btheta)\big)^{-1}_{ii}.
\]
For every $i \in \mathcal{A}_{\mathrm{sub}}$, $\big(\bI^{(h)}(\btheta)\big)^{-1}_{ii} = (\rho_i^{(h)} I(\theta_i))^{-1}$, so the first bound above gives
\[
    \Big|\big(\nabla \bm f^{(h)}_{\brho^{(h)}}(\boldsymbol{\theta})\big)_{k,i} \big(\nabla \bm f^{(h)}_{\brho^{(h)}}(\boldsymbol{\theta})\big)_{j,i} \big(\bI^{(h)}(\btheta)\big)^{-1}_{ii}\Big|
    = O\!\left(h (\rho_i^{(h)})^{4/3} (\rho_i^{(h)})^{-1}\right)
    = O\!\left(h e^{-c_i h / 3 + o(h)}\right).
\]
For every $i \in \mathcal{A}^*$, symmetry among the optimal arms and $\sum_{a\in\mathcal{A}} \rho_a^{(h)} = 1$ yield $\rho_i^{(h)} = \frac{1}{|\mathcal{A}^*|}\big(1 - \sum_{a\in\mathcal{A}_{\mathrm{sub}}} \rho_a^{(h)}\big) = \frac{1}{|\mathcal{A}^*|} - O(e^{-\min_{a\in\mathcal{A}_{\mathrm{sub}}} c_a h + o(h)})$, so $\big(\bI^{(h)}(\btheta)\big)^{-1}_{ii} = \frac{|\mathcal{A}^*|}{I(\theta_i)} + o(1) = \Theta(1)$.
\begin{itemize}
    \item If either $k \in \mathcal{A}_{\mathrm{sub}}$, $j \in \mathcal{A}_{\mathrm{sub}}$, or $\mathcal{A}^* = \{k^*\}$, every product in the sum over $i \in \mathcal{A}^*$ contains at least one $O(h^{1/2} e^{-c_{\min} h/2 + o(h)})$ factor and at most one $O(\sqrt{h})$ factor, yielding $\bLambda^{(h)}_{k,j,2} = O(h e^{-c'  h})$ for some constant  $c' \in(0, \min(c_{\min}/2,\min_i c_i/3))$ (and hence $O(h^2 e^{-ch})$ for any $c \in (0, c')$).
    \item If $|\mathcal{A}^*| > 1$ and $k_1^*, k_2^* \in \mathcal{A}^*$, substituting the $\Theta(\sqrt{h})$ asymptotics into the sum over $i \in \mathcal{A}^*$ yields
    \[
        \Lambda^{(h)}_{k_1^*, k_2^*,2} = \begin{cases}
            \dfrac{|\mathcal{A}^*|^2}{(|\mathcal{A}^*|-1)I(\theta^*)}\alpha^2 h + o(h) = \Theta(h), & k_1^* = k_2^*, \\[10pt]
            -\dfrac{|\mathcal{A}^*|^2}{(|\mathcal{A}^*|-1)^2 I(\theta^*)}\alpha^2 h + o(h) = -\Theta(h), & k_1^* \neq k_2^*.
        \end{cases}
    \]
\end{itemize}

Finally, we deduce the stated bounds for $\bI^{(h)}(\btheta)$ and $\bLambda^{(h)}$. Choosing $c > 0$ strictly smaller than $\min\big(\{c' \}\cup\{c_{\min}/2\} \cup \{c_i/3 : i \in \mathcal{A}_{\mathrm{sub}}\}\big)$ absorbs all $o(h)$ terms in the exponents:
\begin{enumerate}
    \item When $\mathcal{A}^* = \{k^*\}$, $\rho_k^{(h)} = O(e^{-ch})$ for $k \neq k^*$ gives $I^{(h)}_{k,k}(\btheta) = \rho_k^{(h)} I(\theta_k) = O(e^{-ch})$, while $\rho_{k^*}^{(h)} = 1 - \sum_{k\neq k^*} \rho_k^{(h)} = 1 - O(e^{-ch})$ gives $I^{(h)}_{k^*,k^*}(\btheta) = I(\theta_{k^*}) - O(e^{-ch})$. Moreover, every entry of $\bm V^{(h)} = \mathrm{diag}(\brho^{(h)}) - \brho^{(h)}(\brho^{(h)})^\top$ is $O(e^{-ch})$, so $\|\bm V^{(h)}\|_\infty = O(e^{-ch})$. Combining this with $\|\bLambda_2^{(h)}\|_\infty = O(h^2 e^{-ch})$ gives $\|\bLambda^{(h)}_{\ell}\|_\infty = O(h^2 e^{-ch})$ for~ $\ell\in\{1,2\}$.
    \item When $|\mathcal{A}^*| > 1$, $\rho_k^{(h)} = O(e^{-ch})$ for $k \notin \mathcal{A}^*$ yields $I^{(h)}_{k,k}(\btheta) = O(e^{-ch})$, while $\rho_{k^*}^{(h)} = \frac{1}{|\mathcal{A}^*|} - O(e^{-ch})$ yields $I^{(h)}_{k^*,k^*}(\btheta) = \frac{1}{|\mathcal{A}^*|} I(\theta_{k^*}) - O(e^{-ch})$ for all $k^* \in \mathcal{A}^*$. For $\bm V^{(h)}$, entries with $k \notin \mathcal{A}^*$ or $j \notin \mathcal{A}^*$ are $O(e^{-ch})$ and entries with $k,j \in \mathcal{A}^*$ are $O(1)$. Adding $\bm V^{(h)}$ to $\bLambda_2^{(h)}$ and $2\bLambda_2^{(h)}$ therefore preserves $\Lambda^{(h)}_{k,j,\ell} = O(h^2 e^{-ch})$ whenever $k \notin \mathcal{A}^*$ or $j \notin \mathcal{A}^*$, while the $\pm\Theta(h)$ entries of $\bLambda_2^{(h)}$ on $\mathcal{A}^* \times \mathcal{A}^*$ dominate the $O(1)$ terms of $\bm V^{(h)}$, giving $|\Lambda^{(h)}_{k_1^*, k_2^*, \ell}| = \Theta(h)$ for all $k_1^*, k_2^* \in \mathcal{A}^*$ and $\ell \in \{1,2\}$. \qedhere
\end{enumerate}
\end{proof}

\section{Finite-sample assessment of asymptotic normality}
\label{sec:supp_asymptotic_normality}

We extend the numerical investigation of asymptotic
normality presented in the main text by examining the
finite-sample distributions of the rescaled maximum
likelihood estimators under TS, $\mathrm{PTS}(h)$ with
$h\in\{1,10,100\}$, and equal randomisation (ER), for both
Bernoulli and Gaussian outcomes.

\begin{figure}[htbp]
\centering
\includegraphics[width=1\textwidth]
{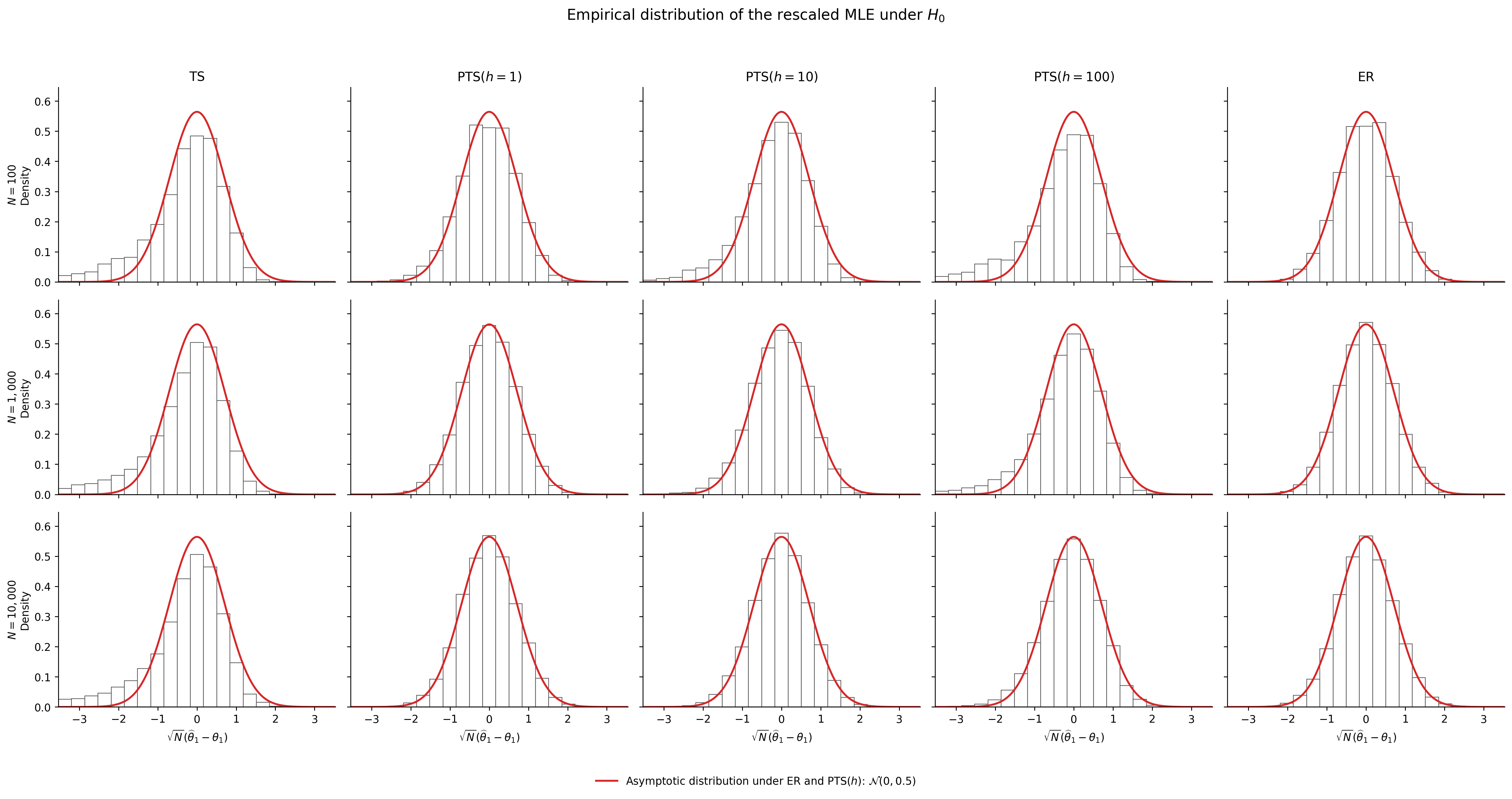}
\caption{
Empirical sampling distributions of the rescaled
arm-1 MLE under $H_0$ for Bernoulli outcomes.
The red curve represents $\mathcal{N}(0,0.5)$.
Reported percentages indicate the empirical mass
outside the displayed range.
}
\label{fig:supp_bernoulli_convergence}
\end{figure}

\begin{figure}[htbp]
\centering
\includegraphics[width=1\textwidth]
{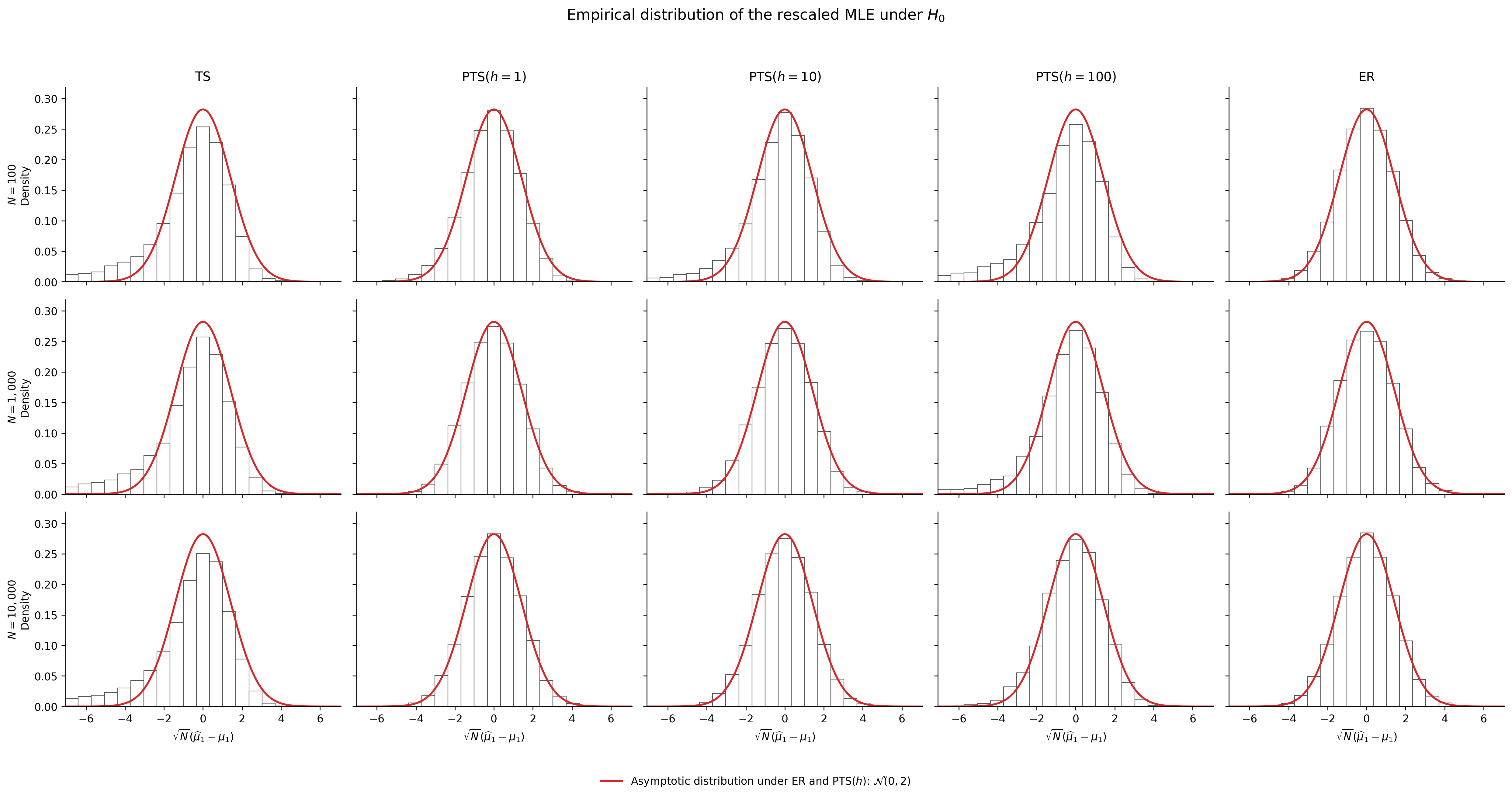}
\caption{
Empirical sampling distributions of the rescaled
arm-1 MLE under $H_0$ for Gaussian outcomes.
The red curve represents $\mathcal{N}(0,2)$.
Reported percentages indicate the empirical mass
outside the displayed range.
}
\label{fig:supp_gaussian_convergence}
\end{figure}

We consider the null hypothesis of equal arm means, with $\theta_1=\theta_2=0.5$ for Bernoulli
outcomes and $\mu_1=\mu_2=0$ for Gaussian outcomes with
known variance $\sigma^2=1$. For each allocation strategy
and total sample size $N\in\{100,1000,10000\}$, we
generate $M=10,000$ independent MC replications. Figures~\ref{fig:supp_bernoulli_convergence}
and~\ref{fig:supp_gaussian_convergence} report the
empirical sampling distributions of
$\sqrt{N}(\hat{\theta}_1-\theta_1)$ and
$\sqrt{N}(\hat{\mu}_1-\mu_1)$, respectively.
Under balanced limiting allocation, the corresponding
asymptotic distributions are $\sqrt{N}(\hat{\theta}_1-\theta_1)
\xrightarrow{d}
\mathcal{N}(0,0.5)$ for Bernoulli outcomes parameterised by the success
probability, and $\sqrt{N}(\hat{\mu}_1-\mu_1)
\xrightarrow{d}
\mathcal{N}(0,2)$ for Gaussian outcomes. These distributions constitute
the theoretical limits for finite-$h$ PTS and ER under
$H_0$, and serve as reference distributions for TS.

The results exhibit a consistent pattern across the
two outcome models. Under TS, the empirical sampling
distributions remain markedly asymmetric, with a
pronounced left tail and persistent deviations from
the Gaussian reference as the sample size increases. In contrast, for every considered finite value of $h$,
the empirical distributions under $\mathrm{PTS}(h)$
become increasingly consistent with their theoretical
Gaussian limits. The quality of the normal approximation
at finite sample sizes, however, depends substantially
on $h$. While $\mathrm{PTS}(1)$ exhibits close agreement
with the limiting distribution at relatively small
sample sizes, larger values of $h$ produce more
pronounced finite-sample deviations.  These findings provide numerical support for the
asymptotic normality established in the main text,
while highlighting the effect of $h$ on the
finite-sample accuracy of the normal approximation.
In particular, larger values of $h$ require
larger sample sizes for the asymptotic approximation
to become accurate, reflecting the increased
adaptivity of the allocation rule.

\section{Additional simulation results and operating characteristics}
\label{app:gaussian_simulation}

We extend the simulation study presented in
Section 4 to Gaussian outcomes with
known variance $\sigma^2=1$, considering both the null
hypothesis $H_0:\mu_1=\mu_2=0$ and the alternative
$H_1:(\mu_1,\mu_2)=(0.2,0)$.
We use identical, weakly informative Gaussian priors,
$\mu_k\sim\mathcal{N}(0,100)$ for $k\in\mathcal A$,
and retain the same experimental design as in the
Bernoulli case, with $N=1000$ allocation rounds.

\begin{figure}[htbp]
\centering
\includegraphics[width=\textwidth]{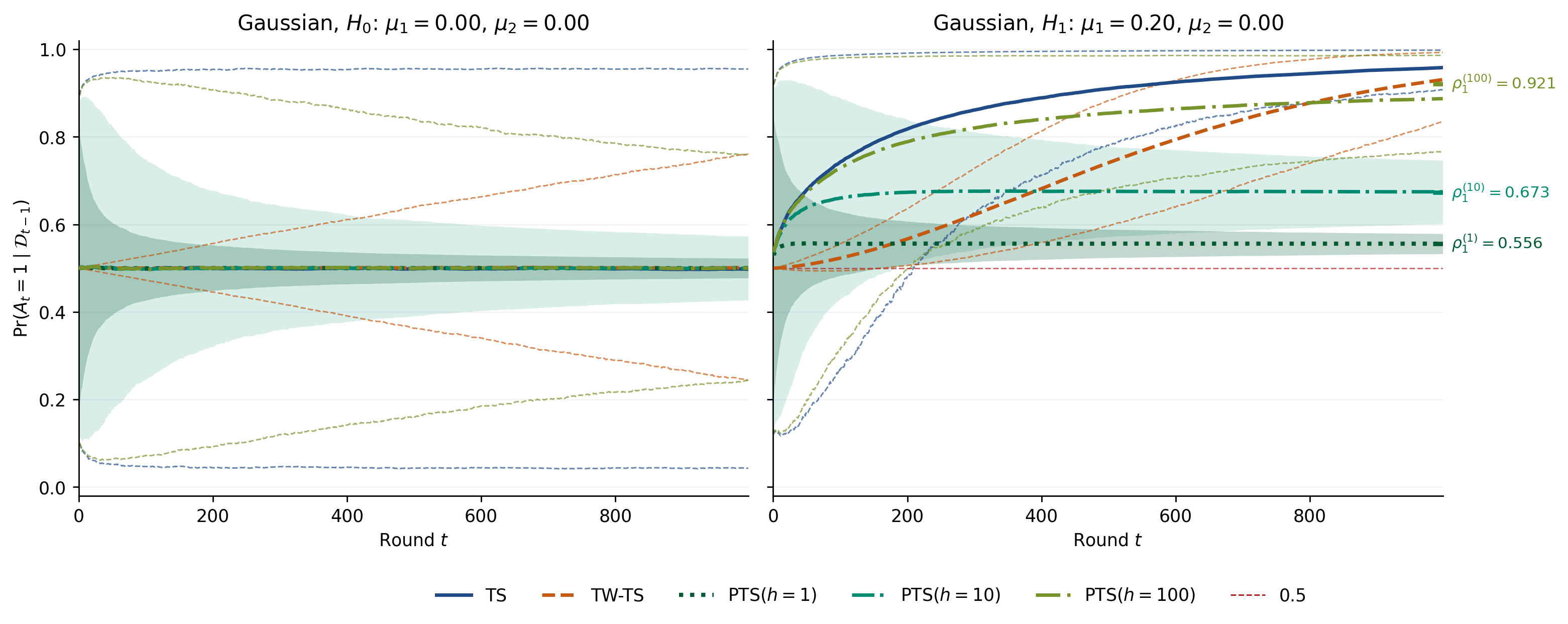}
\caption{
Evolution of arm~1 allocation probabilities for Gaussian
outcomes under (a) $H_0:\mu_1=\mu_2=0$ and
(b) $H_1:(\mu_1,\mu_2)=(0.2,0)$.
Curves represent MC means, with shaded regions indicating
pointwise $10\%$--$90\%$ empirical quantile bands across
$M=10000$ replications over $T=1000$ adaptive allocation
rounds.
}
\label{fig:gaussian_allocation}
\end{figure}

Figure~\ref{fig:gaussian_allocation} reports the MC mean,
averaged over $M=10000$ independent replications, and the
pointwise $10\%$--$90\%$ empirical quantile band of the
arm~1 allocation probabilities
$\pi_{1,t}=\Pr(A_t=1\mid\mathcal D_{t-1})$ over time. The results closely mirror those obtained for Bernoulli
outcomes. Under $H_0$, $\mathrm{PTS}(h)$ progressively
reduces allocation variability as $h$ decreases, with
$\mathrm{PTS}(1)$ maintaining allocation probabilities
close to $1/2$. Under $H_1$, larger values of $h$
increasingly favour the superior arm while preserving
strictly positive limiting allocation probabilities
for both arms. These findings are consistent with
the theoretical and numerical results presented
in the main text.

To further investigate the practical implications of
the allocation dynamics, we evaluate the frequentist
operating characteristics of each strategy for both
Bernoulli and Gaussian outcomes. In addition to TS,
TW-TS, and $\mathrm{PTS}(h)$ with $h\in\{1,10,100\}$,
we consider equal randomisation (ER) as a non-adaptive
benchmark and information-weighted allocation as an
additional response-adaptive comparator. Following \citet{gajewski2023}, information-weighted
allocation assigns participants to arm $k$ with probability
\[
\pi_{k,t}^{\mathrm{IW}}
\propto
\left(
\frac{
\pi_{k,t}^{\mathrm{TS}}
\operatorname{Var}(\theta_k\mid\mathcal D_{t-1})
}{
N_{k,t-1}+1
}
\right)^{1/4},
\]
where $\pi_{k,t}^{\mathrm{TS}}$ is the posterior
probability that arm $k$ is optimal and $N_{k,t-1}$
is the number of participants previously allocated
to that arm. The policy balances participant benefit
and information collection by weighting the posterior
probability of optimality by the approximate reduction
in posterior variance from an additional observation.

For each model, allocation strategy, and hypothesis,
we perform both one-sided and two-sided $Z$-tests
at the nominal significance level $\alpha=0.05$,
using the same MC trials as those underlying
Figures~\ref{fig:allocation_probabilities}
and~\ref{fig:gaussian_allocation}. Table~\ref{tab:operating_characteristics} reports the
empirical type-1 error, power, and mean percentage of
participants allocated to arm~1, together with their
$95\%$ MC confidence intervals. The standard deviation
of the allocation percentages quantifies allocation
variability across trials, while the mean allocation
under $H_1$ measures participant benefit.

The results are consistent across both outcome models
and testing procedures. Under $H_0$, all strategies yield
mean allocation percentages close to $50\%$, but differ
substantially in their variability across trials.
TS exhibits the largest standard deviations ($28.25$
and $28.63$ percentage points for Bernoulli and Gaussian
outcomes, respectively), whereas $\mathrm{PTS}(1)$
substantially reduces this variability, approaching ER.

TS exhibits substantial type-1 error inflation and the
lowest empirical power. In contrast, $\mathrm{PTS}(1)$
achieves type-1 error and power close to those of ER,
while allocating approximately five additional percentage
points of participants to the superior arm.
Increasing $h$ improves participant benefit at the expense
of inferential performance, with $\mathrm{PTS}(10)$
providing an intermediate trade-off by allocating
approximately two-thirds of participants to the superior
arm while maintaining relatively high power and limited
type-1 error inflation.

TW-TS and information-weighted allocation offer
similar intermediate trade-offs, with the latter
achieving lower type-1 error and higher power at
the expense of reduced participant benefit.
\begin{table}[!htbp]
\centering
\caption{
Empirical Type I error, statistical power, and arm-1 allocation
across allocation strategies for Bernoulli and Gaussian outcomes.
Both one-sided and two-sided $Z$-tests are performed at a nominal
significance level of $\alpha=0.05$.
Results are based on $M=10{,}000$ MC replications,
with $N=1{,}000$ rounds.
}
\label{tab:operating_characteristics}

\begin{threeparttable}
\scriptsize
\setlength{\tabcolsep}{4pt}
\renewcommand{\arraystretch}{1.25}

\begin{adjustbox}{max width=\linewidth}
\begin{tabular}{lcccccc}
\toprule

& \multicolumn{2}{c}{\textbf{Two-sided test}}
& \multicolumn{2}{c}{\textbf{One-sided test}}
& \multicolumn{2}{c}{\textbf{Arm 1 allocation (\%)}} \\

\cmidrule(lr){2-3}
\cmidrule(lr){4-5}
\cmidrule(lr){6-7}

\textbf{Strategy}
& \makecell{\textbf{Type I error}\\\textbf{[95\% CI]}}
& \makecell{\textbf{Power}\\\textbf{[95\% CI]}}
& \makecell{\textbf{Type I error}\\\textbf{[95\% CI]}}
& \makecell{\textbf{Power}\\\textbf{[95\% CI]}}
& \makecell{\textbf{$H_0$: Mean (SD)}\\\textbf{[95\% CI]}}
& \makecell{\textbf{$H_1$: Mean (SD)}\\\textbf{[95\% CI]}} \\

\midrule

\multicolumn{7}{l}{\textbf{Panel A: Bernoulli outcomes}} \\

\addlinespace[3pt]

TS
& \makecell{0.1324\\$[0.1259,0.1392]$}
& \makecell{0.6327\\$[0.6232,0.6421]$}
& \makecell{0.1067\\$[0.1008,0.1129]$}
& \makecell{0.8004\\$[0.7925,0.8081]$}
& \makecell{50.15 (28.25)\\$[49.59,50.70]$}
& \makecell{88.19 (12.04)\\$[87.96,88.43]$}
\\

TW-TS
& \makecell{0.0587\\$[0.0543,0.0635]$}
& \makecell{0.8669\\$[0.8601,0.8734]$}
& \makecell{0.0555\\$[0.0512,0.0602]$}
& \makecell{0.9296\\$[0.9244,0.9345]$}
& \makecell{49.98 (9.53)\\$[49.79,50.17]$}
& \makecell{72.83 (6.87)\\$[72.70,72.97]$}
\\

PTS($h=1$)
& \makecell{0.0540\\$[0.0497,0.0586]$}
& \makecell{0.8915\\$[0.8853,0.8974]$}
& \makecell{0.0515\\$[0.0473,0.0560]$}
& \makecell{0.9405\\$[0.9357,0.9450]$}
& \makecell{50.01 (2.69)\\$[49.95,50.06]$}
& \makecell{54.93 (2.68)\\$[54.88,54.99]$}
\\

PTS($h=10$)
& \makecell{0.0536\\$[0.0494,0.0582]$}
& \makecell{0.8759\\$[0.8693,0.8822]$}
& \makecell{0.0531\\$[0.0489,0.0577]$}
& \makecell{0.9345\\$[0.9295,0.9392]$}
& \makecell{50.05 (8.05)\\$[49.90,50.21]$}
& \makecell{66.69 (7.57)\\$[66.54,66.84]$}
\\

PTS($h=100$)
& \makecell{0.0986\\$[0.0929,0.1046]$}
& \makecell{0.7793\\$[0.7711,0.7873]$}
& \makecell{0.0819\\$[0.0767,0.0874]$}
& \makecell{0.8838\\$[0.8774,0.8899]$}
& \makecell{50.12 (20.82)\\$[49.71,50.53]$}
& \makecell{83.18 (12.17)\\$[82.94,83.42]$}
\\

\makecell[l]{Information-weighted\\allocation}
& \makecell{0.0561\\$[0.0518,0.0608]$}
& \makecell{0.8804\\$[0.8739,0.8866]$}
& \makecell{0.0530\\$[0.0488,0.0576]$}
& \makecell{0.9353\\$[0.9303,0.9400]$}
& \makecell{49.98 (6.58)\\$[49.85,50.11]$}
& \makecell{68.23 (7.06)\\$[68.09,68.37]$}
\\

ER
& \makecell{0.0505\\$[0.0464,0.0550]$}
& \makecell{0.8937\\$[0.8875,0.8996]$}
& \makecell{0.0514\\$[0.0472,0.0559]$}
& \makecell{0.9422\\$[0.9375,0.9466]$}
& \makecell{50.00 (1.58)\\$[49.96,50.03]$}
& \makecell{49.99 (1.60)\\$[49.96,50.02]$}
\\

\midrule

\multicolumn{7}{l}{\textbf{Panel B: Gaussian outcomes}} \\

\addlinespace[3pt]

TS
& \makecell{0.1373\\$[0.1307,0.1442]$}
& \makecell{0.6219\\$[0.6124,0.6314]$}
& \makecell{0.1084\\$[0.1025,0.1146]$}
& \makecell{0.7920\\$[0.7839,0.7998]$}
& \makecell{49.93 (28.63)\\$[49.37,50.49]$}
& \makecell{87.55 (13.32)\\$[87.29,87.81]$}
\\

TW-TS
& \makecell{0.0580\\$[0.0536,0.0628]$}
& \makecell{0.8582\\$[0.8512,0.8649]$}
& \makecell{0.0585\\$[0.0541,0.0633]$}
& \makecell{0.9223\\$[0.9169,0.9274]$}
& \makecell{50.06 (9.44)\\$[49.88,50.25]$}
& \makecell{72.62 (7.05)\\$[72.48,72.76]$}
\\

PTS($h=1$)
& \makecell{0.0462\\$[0.0423,0.0505]$}
& \makecell{0.8762\\$[0.8696,0.8825]$}
& \makecell{0.0490\\$[0.0449,0.0534]$}
& \makecell{0.9287\\$[0.9235,0.9336]$}
& \makecell{50.00 (2.98)\\$[49.94,50.05]$}
& \makecell{55.57 (3.00)\\$[55.51,55.63]$}
\\

PTS($h=10$)
& \makecell{0.0555\\$[0.0512,0.0602]$}
& \makecell{0.8647\\$[0.8579,0.8713]$}
& \makecell{0.0521\\$[0.0479,0.0566]$}
& \makecell{0.9198\\$[0.9143,0.9250]$}
& \makecell{49.97 (9.00)\\$[49.79,50.14]$}
& \makecell{66.96 (8.48)\\$[66.79,67.12]$}
\\

PTS($h=100$)
& \makecell{0.1041\\$[0.0983,0.1102]$}
& \makecell{0.7662\\$[0.7578,0.7744]$}
& \makecell{0.0860\\$[0.0807,0.0917]$}
& \makecell{0.8709\\$[0.8642,0.8773]$}
& \makecell{50.03 (21.49)\\$[49.61,50.45]$}
& \makecell{82.71 (13.04)\\$[82.45,82.96]$}
\\

\makecell[l]{Information-weighted\\allocation}
& \makecell{0.0513\\$[0.0471,0.0558]$}
& \makecell{0.8715\\$[0.8648,0.8779]$}
& \makecell{0.0542\\$[0.0499,0.0588]$}
& \makecell{0.9284\\$[0.9232,0.9333]$}
& \makecell{50.04 (6.52)\\$[49.92,50.17]$}
& \makecell{68.14 (7.18)\\$[68.00,68.28]$}
\\

ER
& \makecell{0.0480\\$[0.0440,0.0524]$}
& \makecell{0.8782\\$[0.8716,0.8845]$}
& \makecell{0.0477\\$[0.0437,0.0521]$}
& \makecell{0.9302\\$[0.9250,0.9350]$}
& \makecell{49.98 (1.58)\\$[49.95,50.02]$}
& \makecell{50.01 (1.57)\\$[49.98,50.04]$}
\\

\bottomrule
\end{tabular}
\end{adjustbox}

\end{threeparttable}
\end{table}

\end{document}